\documentclass[preprint,12pt]{elsarticle}

\usepackage{amsmath,amssymb}
\usepackage{amsthm}
\usepackage{mathtools}
\mathtoolsset{showonlyrefs}
\usepackage{bm}
\usepackage{multirow}
\usepackage{booktabs}
\usepackage{xurl}

\biboptions{sort&compress}

\theoremstyle{plain}
\newtheorem{Thm}{Theorem}[section]
\newtheorem{Lem}[Thm]{Lemma}
\newtheorem{Cor}[Thm]{Corollary}
\newenvironment{Proof}{\begin{proof}}{\end{proof}}

\newcommand{\Hz}{H^1_0(\Omega)}
\newcommand{\Lt}{L^2(\Omega)}
\newcommand{\Aperp}{{\mathcal A}_\bot^{-1}}
\newcommand{\B}{{\mathcal B}}

\journal{Applied Numerical Mathematics}

\begin{document}

\begin{frontmatter}



\title{Verifying the bijectivity of linearized elliptic operators
using Schur complement coercivity and the hypercircle method}


\author{Kouta Sekine} 
\ead{k.sekine@computation.jp}

\affiliation{organization={Department of Computer Science, Chiba Institute of Technology},
            addressline={2-17-1 Tsudanuma}, 
            city={Narashino},
            postcode={275-0016}, 
            state={Chiba},
            country={Japan}}

\begin{abstract}
We propose a numerical verification method that proves the existence of a solution of an elliptic
boundary value problem with a convection term in a neighborhood of a finite element approximation.
The bijectivity of the linearized operator is reduced to that of the Schur complement with respect to
a finite-dimensional subspace and its orthogonal complement. We improve the sufficient condition for
the bijectivity of the Schur complement in two ways. First, we replace the norm estimate based on the
Neumann series by a coercivity estimate of the Schur complement on the complement based on the
Lax--Milgram theorem. Coercivity of the linearized operator itself is not assumed, and the estimate of
the direct action on the complement is kept of the order of the square of the projection error constant
even with the convection term. Second, we bound the norm of the action through the finite-dimensional part
by an a posteriori error estimate of the hypercircle method with Raviart--Thomas spaces instead of an
a priori estimate with the projection error constant. Numerical experiments show that, for
discretizations on which existing criteria based on projection error constants fail to prove bijectivity,
the proposed method proves the bijectivity for all of them and the existence of a solution for some of them.
\end{abstract}


\end{frontmatter}



\section{Introduction}\label{sec:intro}

The purpose of this paper is to show, by a computer-assisted proof, that the elliptic boundary value problem with a convection term on a bounded polygonal or polyhedral domain $\Omega \subset {\mathbb R}^d$ with $d \in \{ 1, 2, 3 \}$,
\begin{align}
	\label{eq:problem}
	\left\{ \begin{array}{ll}
		-\Delta u = b \cdot \nabla u + g(u) & \mbox{in} ~ \Omega, \\
		u = 0 & \mbox{on} ~ \partial \Omega
	\end{array} \right.
\end{align}
has a solution in a neighborhood of an approximate solution obtained by the finite element method.
Here, $b \in W^{1, \infty}(\Omega)^d$ is a given convection field, and $g: \Hz \rightarrow H^{-1}(\Omega)$ is a univariate polynomial in $u$, which is assumed to be continuously Fr\'echet differentiable.
In particular, we propose a new method for verifying the bijectivity of the linearized operator, which is required in the computer-assisted proof, without assuming its coercivity; the method uses the Lax--Milgram theorem and an a posteriori error estimate by the hypercircle method.

We denote the inner product and the norm of $L^2(\Omega)$ by $(\cdot, \cdot)_{L^2}$ and $\| \cdot \|_{L^2}$, respectively.
For a vector-valued function $v : \Omega \rightarrow {\mathbb R}^d$, we define
$\| v \|_{L^\infty} := \operatorname*{ess\,sup}_{x \in \Omega} | v(x) |_2$ using the Euclidean norm $| \cdot |_2$ of ${\mathbb R}^d$.
We endow $H^1_0(\Omega)$ with the inner product $(u, v)_{H^1_0} := (\nabla u, \nabla v)_{L^2}$ and the norm $\| u \|_{H^1_0} := \sqrt{(u, u)_{H^1_0}}$.
Let $H^{-1}(\Omega)$ be the dual space of $H^1_0(\Omega)$, and let $\langle \cdot, \cdot \rangle$ denote the duality pairing.
For Banach spaces $X$ and $Y$, we denote by $\B(X, Y)$ the space of all bounded linear operators from $X$ to $Y$ with the norm
$\| T \|_{\B(X, Y)} := \sup \{ \| T u \|_Y / \| u \|_X : u \in X \setminus \{ 0 \} \}$.
We write $\B(X) := \B(X, X)$.
We define ${\mathcal A} : \Hz \rightarrow H^{-1}(\Omega)$ by $\langle {\mathcal A} u, v \rangle := (u, v)_{H^1_0}$, $u, v \in \Hz$.
The operator ${\mathcal A}$ is the weak form of $-\Delta$ and is bijective by the Riesz representation theorem.
The norm of $H^{-1}(\Omega)$ is defined by $\| g \|_{H^{-1}} := \| {\mathcal A}^{-1} g \|_{H^1_0}$, and
$L^2(\Omega)$ is embedded in $H^{-1}(\Omega)$ by $v \mapsto (\cdot, v)_{L^2}$.

Setting $f(u) := b \cdot \nabla u + g(u)$, we can write \eqref{eq:problem} as the operator equation
\begin{align}
	F(u) := {\mathcal A} u - f(u) = 0, \qquad F : \Hz \rightarrow H^{-1}(\Omega).
\end{align}
Then $F$ is continuously Fr\'echet differentiable, and its derivative at $v \in \Hz$ is
\begin{align}
	\label{eq:Fprime}
	F'[v] = {\mathcal A} - f'[v], \qquad f'[v] = b \cdot \nabla + g'[v].
\end{align}

In an existence proof by verified numerical computation, for an approximate solution $\hat{u} \in \Hz$,
the existence of a solution $u$ of $F(u) = 0$ satisfying $\| u - \hat{u} \|_{H^1_0} \le \rho$ is proved together with a concrete $\rho > 0$.
In this process,
\begin{itemize}
	\item the proof of the bijectivity of the linearized operator $F'[\hat{u}]$
	\item the computation of upper bounds of the norm $\| F'[\hat{u}]^{-1} \|_{\B(H^{-1}, H^1_0)}$ of the inverse operator and of the norm of the Newton correction $F'[\hat{u}]^{-1} F(\hat{u})$
\end{itemize}
are important.
Let $V_N$ be an $N$-dimensional subspace of $H^1_0(\Omega)$ with basis $\{ \psi_1, \cdots, \psi_N \}$.
In what follows, the mesh of $\Omega$ is a partition into intervals for $d = 1$, a triangulation for $d = 2$, and a tetrahedral mesh for $d = 3$, and we mainly assume that $V_N$ is the finite element space of continuous piecewise polynomials of degree $k$ on the mesh.
The Ritz projection $R_N : \Hz \rightarrow V_N$ is defined by
$( (I - R_N) u, v_N )_{H^1_0} = 0$, $\forall v_N \in V_N$.
Let $V_\bot$ be the $H^1_0$-orthogonal complement of $V_N$.
We use the operator $\Aperp := (I - R_N) {\mathcal A}^{-1} : H^{-1}(\Omega) \rightarrow V_\bot$ as a single symbol and
define the projection error constant by
\begin{align}
	C_h := \sup_{\eta \in \Lt \setminus \{ 0 \}}
	\frac{\| \Aperp \eta \|_{H^1_0}}{\| \eta \|_{L^2}}.
\end{align}
The constant $C_h$ can be bounded from above by the Liu--Oishi method \cite{liu2013verified,takayasu2014remarks}, \cite[Theorem~2.3]{liu2024guaranteed}.
The approach of estimating $F'[\hat{u}]^{-1}$ by decomposing $H^1_0(\Omega)$ into $V_N$ and $V_\bot$ and
combining the verification of a finite-dimensional matrix with projection error estimates on the complement
goes back to the argument of Bouc \cite{bouc1972galerkin}, which is based on Urabe's Galerkin method for periodic ordinary differential equations,
and was extended by Oishi to general operator equations on Banach spaces
\cite{oishi1995numerical}. For elliptic operators, Nakao--Hashimoto--Watanabe
\cite{nakao2005numerical} gave a method for verifying the bijectivity using the orthogonal projection of $H^1_0(\Omega)$ and constructive a priori error estimates,
and Kinoshita--Watanabe--Nakao \cite{kinoshita2016remarks} and
Watanabe--Kinoshita--Nakao \cite{watanabe2020improvements} improved the estimates in the same direction.
In particular, two types of sufficient conditions for second-order linear elliptic operators with a convection term
are given in \cite{watanabe2020improvements},
and estimates on general Hilbert spaces are treated in \cite{watanabe2016norm,watanabe2023efficient}.
On the other hand, Sekine--Nakao--Oishi \cite{sekine2020schur} represented the linearized operator as a
$2 \times 2$ block operator with respect to $V_N$ and $V_\bot$ and gave a method that reduces, by infinite-dimensional Gaussian elimination,
the bijectivity of the linearized operator to the bijectivity of a finite-dimensional operator on $V_N$ and of the Schur complement on $V_\bot$; this method has been applied to systems of elliptic partial differential equations \cite{sekine2021software} and
to subharmonic solutions of the delayed van der Pol--Duffing equation \cite{takashima2026gaussian}.

Let $\hat{u} \in V_N$ and $g'[\hat{u}] \in \B(\Lt)$; then
$f'[\hat{u}] \in \B(\Hz, \Lt)$.
In the method using the Schur complement, the bijectivity of $F'[\hat{u}]$ is reduced to the bijectivity of the operator
$T := R_N {\mathcal A}^{-1} ( {\mathcal A} - f'[\hat{u}] ) |_{V_N} : V_N \rightarrow V_N$ on $V_N$ and of the Schur complement
\begin{align}
	\label{eq:defS}
	\begin{aligned}
		S &:= I_{V_\bot} - \Xi - \Theta, \qquad
		\Xi := \Aperp f'[\hat{u}] |_{V_\bot}, \\
		\Theta &:= \Aperp f'[\hat{u}] |_{V_N} \, T^{-1} R_N {\mathcal A}^{-1} f'[\hat{u}] |_{V_\bot}
	\end{aligned}
\end{align}
on $V_\bot$, which is defined when $T$ is bijective. That is, if $T$ and $S$ are bijective, then $F'[\hat{u}]$ is bijective
\cite{sekine2020schur}.
In this paper, we assume the following three conditions.
\begin{description}
	\item[(A1)]
	For $\hat{u} \in V_N$, $g(\hat{u}) \in \Lt$ and $g'[\hat{u}] \in \B(\Lt)$ hold, and there exists a linear map $f'[\hat{u}]^{*} : V_N \rightarrow \Lt$ satisfying
	\begin{align}
		\label{eq:formaladj}
		( f'[\hat{u}] v, \phi_N )_{L^2} = ( v, f'[\hat{u}]^{*} \phi_N )_{L^2},
		\qquad \forall v \in \Hz, ~ \forall \phi_N \in V_N.
	\end{align}
	\item[(A2)]
	The operator $T : V_N \rightarrow V_N$ is bijective.
	\item[(A3)]
	There exist finite-dimensional subspaces $X_M$, $X_M^{\sharp}$ of $L^2(\Omega)$ such that
	$f'[\hat{u}] \phi_N \in X_M$ and
	$f'[\hat{u}]^{*} \phi_N \in X_M^{\sharp}$ hold for any $\phi_N \in V_N$.
\end{description}
When $V_N$ is the finite element space of piecewise polynomials of degree $k$, the gradient $\nabla \phi_N$ of $\phi_N \in V_N$ is discontinuous across elements, and hence we assume that $X_M$, $X_M^{\sharp}$ are spaces of piecewise polynomials that are discontinuous across elements.
Since $T$ is a finite-dimensional operator, the bijectivity of $T$ can be verified as the nonsingularity of a matrix of order $N$.
In contrast, $\Xi$ is the direct action from $V_\bot$ to $V_\bot$, and
$\Theta$ is an infinite-dimensional action that returns to $V_\bot$ through $V_N$ and $T^{-1}$.
The existing methods, from Bouc \cite[Proposition~2]{bouc1972galerkin} and Oishi \cite[Theorem~2.1]{oishi1995numerical} to
Watanabe--Kinoshita--Nakao \cite[Theorems~4 and~5]{watanabe2020improvements},
can all be viewed in terms of the reduction to the Schur complement and can be read as methods that bound the left-hand side of
\begin{align}
	\label{eq:neumann}
	\| \Xi \|_{\B(V_\bot)} + \| \Theta \|_{\B(V_\bot)} < 1
\end{align}
from above and derive the bijectivity of $S$ by the Neumann series.
In the existing methods, the projection error constant $C_h$ appears in both of the estimates of
$\| \Xi \|_{\B(V_\bot)}$ and $\| \Theta \|_{\B(V_\bot)}$.

The first novelty of this paper is to replace, as the sufficient condition for the bijectivity of $S$, the norm estimate \eqref{eq:neumann} based on the Neumann series by
the coercivity based on the Lax--Milgram theorem, that is, the estimate of the inner products
\begin{align}
	\label{eq:coercive}
	\sup_{u \in V_\bot \setminus \{ 0 \}} \frac{( \Xi u, u )_{H^1_0}}{\| u \|_{H^1_0}^2}
	+ \sup_{u \in V_\bot \setminus \{ 0 \}} \frac{( \Theta u, u )_{H^1_0}}{\| u \|_{H^1_0}^2} < 1.
\end{align}
Here, coercivity is required only for the Schur complement $S$ on $V_\bot$, and coercivity of the linearized operator $F'[\hat{u}]$ itself is not assumed.
Since $\| u \|_{L^2} \le C_h \| u \|_{H^1_0}$ holds for $u \in V_\bot$ by the Aubin--Nitsche trick \cite[Lemma~1.1]{nakao2019numerical},
the first term of the existing estimate \eqref{eq:neumann} is estimated as
\begin{align*}
	\| \Xi u \|_{H^1_0} \le C_h \| b \cdot \nabla u + g'[\hat{u}] u \|_{L^2}
	\le C_h \bigl( \| b \|_{L^\infty} + C_h \| g'[\hat{u}] \|_{\B(L^2)} \bigr) \| u \|_{H^1_0},
\end{align*}
and $C_h \| b \|_{L^\infty}$ remains.
On the other hand, for the first term of the proposed estimate \eqref{eq:coercive}, the skew-symmetric part of $b \cdot \nabla$ vanishes by integration by parts, which yields
\begin{align*}
	( \Xi u, u )_{H^1_0} &= ( b \cdot \nabla u + g'[\hat{u}] u, u )_{L^2}
	= \bigl( ( g'[\hat{u}] - \tfrac{1}{2} \mathrm{div}\, b ) u, u \bigr)_{L^2} \\
	&\le C_h^2 \bigl\| g'[\hat{u}] - \tfrac{1}{2} \mathrm{div}\, b \bigr\|_{\B(L^2)} \| u \|_{H^1_0}^2,
\end{align*}
so that the first term is estimated to be of order $C_h^2$ even when $b \not\equiv 0$.

The second novelty is to replace the estimate of the second term $\| \Theta \|_{\B(V_\bot)}$ of \eqref{eq:neumann} based on an a priori error estimate with the projection error constant $C_h$ by
an estimate based on an a posteriori error estimate of the hypercircle method with Raviart--Thomas spaces.
For the Fourier spectral method, Takashima--Shimizu--Sekine \cite{takashima2026gaussian} represented
$\Theta$ exactly as a composition of finite-dimensional operators and computed its norm directly, which significantly improved the estimate.
However, since this technique is restricted to the Fourier spectral method, the norm cannot be computed in the same way for the finite element method.
Therefore, in this paper, we estimate $\| \Theta \|_{\B(V_\bot)}$ also for the finite element method without using the a priori error estimate with the projection error constant,
by an a posteriori error estimate of the hypercircle method that uses the Prager--Synge identity \cite{prager1947approximations,synge1957hypercircle} and
equilibrated fluxes in Raviart--Thomas spaces \cite{kikuchi2007remarks,destuynder1999explicit}.

When a priori error estimates are used as in the existing methods, of the first term $\| \Xi \|_{\B(V_\bot)}$ and the second term $\| \Theta \|_{\B(V_\bot)}$ of \eqref{eq:neumann}, the second term is in general larger and is the dominant term.
Once the estimate of the second term $\| \Theta \|_{\B(V_\bot)}$ is improved by the a posteriori error estimate, which is the second novelty, the first term $\| \Xi \|_{\B(V_\bot)}$ in turn may become larger than the second term and become the dominant term.
The first term is improved by the Lax--Milgram theorem, which is the first novelty.
That is, the two novelties are useful for improving different terms, and by using both of them, the estimate is improved whichever term is the dominant term.

This paper is organized as follows.
In Section~\ref{sec:schur}, we give the sufficient condition for the bijectivity of $S$ based on the Lax--Milgram theorem, which is the first novelty, and the upper bound of $\| \Theta \|_{\B(V_\bot)}$ by the hypercircle method, which is the second novelty.
Furthermore, using them, we derive an upper bound of $\| F'[\hat{u}]^{-1} \|_{\B(H^{-1}, H^1_0)}$.
In Section~\ref{sec:existence}, we present a method for verifying the existence of a solution based on the convergence theorem for the simplified Newton-like method of Sekine--Nakao--Oishi \cite{sekine2021software}.
There, an efficient estimate using the hypercircle method is also applied to the estimate of the norm of the Newton correction $\| F'[\hat{u}]^{-1} F(\hat{u}) \|_{H^1_0}$.
In Section~\ref{sec:numerical}, we compare the proposed method with the existing method of Watanabe--Kinoshita--Nakao \cite{watanabe2020improvements} on a square domain and a nonconvex L-shaped domain and show the effectiveness of the proposed method.
In \ref{app:lower}, we confirm the sharpness of the upper bound obtained by the second novelty by comparing it with a lower bound of $\| \Theta \|_{\B(V_\bot)}$.
In \ref{app:decaprism}, we show the results of applying the proposed method to a three-dimensional decagonal prism domain.

\section{Bijectivity of the Schur complement and estimate of the norm of the inverse operator}\label{sec:schur}

In this section, by the block decomposition of the linearized operator, we reduce the bijectivity of $F'[\hat{u}]$ to the bijectivity of the Schur complement $S$ in \eqref{eq:defS}.
We then give a computable sufficient condition for $S$ to be bijective and an upper bound of $\| S^{-1} \|_{\B(V_\bot)}$.
Furthermore, we express in terms of matrices the norms of the operators passing through the finite-dimensional part, which appear in the estimate of the norm of the inverse operator.

From $F'[\hat{u}] = {\mathcal A} - f'[\hat{u}]$ and the bijectivity of ${\mathcal A}$,
the bijectivity of $F'[\hat{u}]$ is equivalent to the bijectivity of
\begin{align}
	L := {\mathcal A}^{-1} F'[\hat{u}] = I - {\mathcal A}^{-1} f'[\hat{u}] \in \B(\Hz),
\end{align}
and $F'[\hat{u}]^{-1} = L^{-1} {\mathcal A}^{-1}$ holds.
When $L$ is decomposed into blocks with respect to $R_N$, the block on $V_N$ is $T$, and,
by \cite[(19)]{sekine2020schur}, the remaining blocks are
\begin{align}
	\begin{aligned}
		B &:= - R_N {\mathcal A}^{-1} f'[\hat{u}] |_{V_\bot}, \qquad
		C := - \Aperp f'[\hat{u}] |_{V_N}, \\
		D &:= I_{V_\bot} - \Xi = I_{V_\bot} - \Aperp f'[\hat{u}] |_{V_\bot}.
	\end{aligned}
\end{align}
The relations to $\Xi$ and $\Theta$ in \eqref{eq:defS} are $D = I_{V_\bot} - \Xi$, $C T^{-1} B = \Theta$, and we have
\begin{align*}
	S = I_{V_\bot} - \Xi - \Theta = D - C T^{-1} B.
\end{align*}
The following relation between the bijectivity of $T$, $S$ and that of $L$, together with the exact representation of $L^{-1}$ in terms of $T$, $B$, $C$, $S$, is known.

\begin{Thm}[Infinite-dimensional Gaussian elimination {\cite[Lemma~1 and Theorem~1]{sekine2020schur}}]
	\label{thm:gauss}
	Assume that $T$ is bijective. If $S$ is bijective, then $L$ is bijective, and
	\begin{align}
		\begin{pmatrix} R_N L^{-1} \mathfrak{g} \\ (I - R_N) L^{-1} \mathfrak{g} \end{pmatrix}
		= \begin{pmatrix}
			T^{-1} + T^{-1} B S^{-1} C T^{-1} & - T^{-1} B S^{-1} \\
			- S^{-1} C T^{-1} & S^{-1}
		\end{pmatrix}
		\begin{pmatrix} R_N \mathfrak{g} \\ (I - R_N) \mathfrak{g} \end{pmatrix}
	\end{align}
	holds for $\mathfrak{g} \in \Hz$.
\end{Thm}

We denote the matrix 2-norm by $\| \cdot \|_2$.
The norm of $F'[\hat{u}]^{-1}$ can be estimated by the following corollary.

\begin{Cor}[Estimate of the norm of the inverse operator {\cite[Corollary~1]{sekine2020schur}}]
	\label{thm:Linv}
	If $T$ and $S$ are bijective, then
	\begin{align*}
		& \| F'[\hat{u}]^{-1} \|_{\B(H^{-1}, H^1_0)} \\
		& \quad \le
		\left\| \begin{pmatrix}
			\| T^{-1} + T^{-1} B S^{-1} C T^{-1} \|_{\B(V_N)} & \| T^{-1} B S^{-1} \|_{\B(V_\bot, V_N)} \\
			\| S^{-1} C T^{-1} \|_{\B(V_N, V_\bot)} & \| S^{-1} \|_{\B(V_\bot)}
		\end{pmatrix} \right\|_2.
	\end{align*}
\end{Cor}

The operators $Y$, $Z$, $G$ in \cite{sekine2020schur} correspond to $B$, $C$, $D$, respectively.
Therefore, under (A2), the bijectivity of $F'[\hat{u}]$ follows once the bijectivity of $S$ is shown.

\subsection{Sufficient condition for the bijectivity of $S$ based on the Lax--Milgram theorem}

In the existing methods, from Bouc \cite[Proposition~2]{bouc1972galerkin} and Oishi \cite[Theorem~2.1]{oishi1995numerical} to
Watanabe--Kinoshita--Nakao \cite[Theorems~4 and~5]{watanabe2020improvements},
the bijectivity of $S$ can be regarded as having been reduced to the sufficient condition
$\| I_{V_\bot} - S \|_{\B(V_\bot)} \le \| \Xi \|_{\B(V_\bot)} + \| \Theta \|_{\B(V_\bot)} < 1$ based on the Neumann series.
In contrast, in this paper, we give a sufficient condition for the bijectivity of $S$ by the Lax--Milgram theorem as follows.
Here, coercivity is used only for $S$ on $V_\bot$, and coercivity of $F'[\hat{u}]$ is not assumed.

\begin{Thm}[Sufficient condition for the bijectivity of $S$ based on the Lax--Milgram theorem]
	\label{lem:coercive}
	For $\Xi$, $\Theta$ in \eqref{eq:defS}, assume that constants $\nu$ and $\beta$ satisfy
	\begin{align}
		\begin{aligned}
			( \Xi u, u )_{H^1_0} &= ( (I_{V_\bot} - D) u, u )_{H^1_0} \le \nu \| u \|_{H^1_0}^2, \\
			( \Theta u, u )_{H^1_0} &= ( C T^{-1} B u, u )_{H^1_0} \le \beta \| u \|_{H^1_0}^2, \qquad \forall u \in V_\bot.
		\end{aligned}
	\end{align}
	Define $\kappa_{\rm LM}$ by
	\begin{align}\label{def:kappaLM}
		\kappa_{\rm LM} := \nu + \beta.
	\end{align}
	If $\kappa_{\rm LM}< 1$, then $S$ is bijective, and
	\begin{align}
		\label{eq:Sinv}
		\| S^{-1} \|_{\B(V_\bot)} \le \frac{1}{1 - \kappa_{\rm LM}}
	\end{align}
	holds.
\end{Thm}

\begin{Proof}
	For any $u \in V_\bot$, we have
	\begin{align*}
		( S u, u )_{H^1_0}
		= \| u \|_{H^1_0}^2 - ( \Xi u, u )_{H^1_0} - ( \Theta u, u )_{H^1_0}
		\ge ( 1 - \kappa_{\rm LM} ) \| u \|_{H^1_0}^2.
	\end{align*}
	Since $S$ is bounded, $S$ is bijective by the Lax--Milgram theorem.
	For $y \in V_\bot$, we have $( 1 - \kappa_{\rm LM} ) \| S^{-1} y \|_{H^1_0}^2 \le ( y, S^{-1} y )_{H^1_0}
	\le \| y \|_{H^1_0} \| S^{-1} y \|_{H^1_0}$, and hence we obtain
	$\| S^{-1} \|_{\B(V_\bot)} \le 1 / ( 1 - \kappa_{\rm LM} )$.
\end{Proof}

By the Cauchy--Schwarz inequality, for any $u \in V_\bot$, we have
\begin{align*}
	( \Xi u, u )_{H^1_0} \le \| \Xi \|_{\B(V_\bot)} \| u \|_{H^1_0}^2, \qquad
	( \Theta u, u )_{H^1_0} \le \| \Theta \|_{\B(V_\bot)} \| u \|_{H^1_0}^2,
\end{align*}
and hence,
if \eqref{eq:neumann} holds, the condition of Theorem~\ref{lem:coercive} is satisfied with $\nu = \| \Xi \|_{\B(V_\bot)}$, $\beta = \| \Theta \|_{\B(V_\bot)}$.
That is, the sufficient condition of Theorem~\ref{lem:coercive} is no worse than the sufficient condition \eqref{eq:neumann} based on the Neumann series.
On the other hand, $\nu$ only needs to be an upper bound of the numerical range of $\Xi$, and the skew-symmetric part of the convection term does not contribute to the numerical range.
With
\begin{align}
	\label{eq:C2}
	\overline{C}_2 := \| b \|_{L^\infty} + C_h \| g'[\hat{u}] \|_{\B(L^2)},
\end{align}
the estimate of the first term in the existing methods is $\| \Xi \|_{\B(V_\bot)} \le C_h \overline{C}_2$, as shown in Section~\ref{sec:intro}.

\begin{Thm}[Upper bound of the numerical range of the first term]
	\label{thm:firstfield}
	Let
	\begin{align}
		\label{eq:gamma}
		\gamma := \max \left\{ \sup_{w \in \Lt \setminus \{ 0 \}}
		\frac{ \bigl( ( g'[\hat{u}] - \frac{1}{2} \mathrm{div}\, b ) w, w \bigr)_{L^2} }{ \| w \|_{L^2}^2 }, ~ 0 \right\}
	\end{align}
	and
	\begin{align}
		\label{eq:firstfield}
		\nu := \min \{ C_h^2 \gamma, ~ C_h \overline{C}_2 \}.
	\end{align}
	Then $( \Xi u, u )_{H^1_0} \le \nu \| u \|_{H^1_0}^2$ holds for any $u \in V_\bot$.
\end{Thm}

\begin{Proof}
	Since $u \in V_\bot$, we have
	$( \Xi u, u )_{H^1_0} = ( f'[\hat{u}] u, u )_{L^2}$.
	By integration by parts for $u \in \Hz$, we have
	$( b \cdot \nabla u, u )_{L^2} = - \frac{1}{2} ( (\mathrm{div}\, b) u, u )_{L^2}$, and
	combining this identity with $\| u \|_{L^2} \le C_h \| u \|_{H^1_0}$, which follows from the Aubin--Nitsche trick, we obtain
	\begin{align*}
		( f'[\hat{u}] u, u )_{L^2}
		= \left( \left( g'[\hat{u}] - \frac{1}{2} \mathrm{div}\, b \right) u, u \right)_{L^2}
		\le \gamma \| u \|_{L^2}^2 \le C_h^2 \gamma \| u \|_{H^1_0}^2.
	\end{align*}
	On the other hand, from $\| \Xi \|_{\B(V_\bot)} \le C_h \overline{C}_2$ and the Cauchy--Schwarz inequality, we have
	$( \Xi u, u )_{H^1_0} \le C_h \overline{C}_2 \| u \|_{H^1_0}^2$.
	The assertion follows from the two estimates.
\end{Proof}

The norm $\| b \|_{L^\infty}$ does not appear in $C_h^2 \gamma$, and if $\mathrm{div}\, b = 0$, then
$\gamma$ does not depend on $b$.
On the other hand, the upper bound $C_h \overline{C}_2$ of $\| \Xi \|_{\B(V_\bot)}$ contains $\| b \|_{L^\infty}$ and
is only of order $C_h$.
That is, one of the advantages of the estimates in this paper is that, by changing the method for verifying the bijectivity of $S$ from the Neumann series to the Lax--Milgram theorem, the estimate $C_h^2 \gamma$ of order $C_h^2$ can also be chosen for $\nu$.

\subsection{Exact matrix representation of the second term $\Theta$}\label{subsec:explicit-second}

The operator $\Theta = C T^{-1} B$ is the composition of $B : V_\bot \rightarrow V_N$, $T^{-1} : V_N \rightarrow V_N$, and $C : V_N \rightarrow V_\bot$ and
passes through the $N$-dimensional space $V_N$.
Therefore, $\Theta v$ depends on $v \in V_\bot$ only through the $N$ coefficients of $B v$, and the range of $\Theta$ is contained in $C(V_N)$, whose dimension is at most $N$.
In this subsection, using this structure, we represent $\| \Theta \|_{\B(V_\bot)}$ exactly by matrices of order $N$.

In what follows, let $i, j \in \{ 1, \cdots, N \}$.
Under assumptions (A1), (A2) and assumption (A3) on the finite-dimensional subspaces $X_M$, $X_M^{\sharp}$ of $L^2(\Omega)$, we set
\begin{align}
	\label{eq:eta}
	\mathfrak{f}_i := f'[\hat{u}] \psi_i \in X_M, \qquad
	\mathfrak{f}_i^{\sharp} := f'[\hat{u}]^{*} \psi_i \in X_M^{\sharp}.
\end{align}
If $b \equiv 0$, then $f'[\hat{u}]$ is the multiplication operator by an $L^\infty(\Omega)$ function, and
$\mathfrak{f}_i = \mathfrak{f}_i^{\sharp}$ holds.
We define the square matrices of order $N$ by
\begin{align}
	\label{eq:DQG}
	({\bm D})_{ij} := ( \psi_j, \psi_i )_{H^1_0}, \qquad
	({\bm Q})_{ij} := ( f'[\hat{u}] \psi_j, \psi_i )_{L^2}, \qquad
	{\bm G} := {\bm D} - {\bm Q}.
\end{align}
The matrix ${\bm D}$ is symmetric positive definite. Using \eqref{eq:formaladj} with
$v = \psi_j$, $\phi_N = \psi_i$, we have
\begin{align}
	\label{eq:Qeta}
	({\bm Q})_{ij} = ( \mathfrak{f}_j, \psi_i )_{L^2} = ( \psi_j, \mathfrak{f}_i^{\sharp} )_{L^2}.
\end{align}
When $b \not\equiv 0$, ${\bm Q}$ and ${\bm G}$ are nonsymmetric in general.

For $\phi_N = \sum_i p_i \psi_i \in V_N$ and $T \phi_N = \sum_i y_i \psi_i$, we have
\begin{align}
	\label{eq:Tmat}
	{\bm D} {\bm y} = {\bm G} {\bm p}.
\end{align}
Moreover, the bijectivity of $T$ is equivalent to the nonsingularity of ${\bm G}$, and
$T^{-1}$, which lies in the middle of $\Theta = C T^{-1} B$, is represented by the matrix ${\bm G}^{-1} {\bm D}$ with respect to the coefficient vectors \cite[Lemma~2.1]{nakao2019numerical}.

Next, for $B = - R_N {\mathcal A}^{-1} f'[\hat{u}] |_{V_\bot}$, which is on the domain side of $\Theta = C T^{-1} B$, we show that the coefficient vector of $B v$ is determined only by the $N$ inner products $( \Aperp \mathfrak{f}_i^{\sharp}, v )_{H^1_0}$.
\begin{Lem}[Representation on the domain side]
	\label{lem:input}
	For $v \in V_\bot$, define the finite-dimensional vector ${\bm \gamma}_\bot \in {\mathbb R}^N$ by
	$({\bm \gamma}_\bot)_i := ( \Aperp \mathfrak{f}_i^{\sharp}, v )_{H^1_0}$.
	Then the coefficient vector ${\bm x}$ of $R_N {\mathcal A}^{-1} f'[\hat{u}] v$ satisfies
	${\bm D} {\bm x} = {\bm \gamma}_\bot$.
\end{Lem}

\begin{Proof}
	Using \eqref{eq:formaladj} with $\phi_N = \psi_i$ and the fact that $v \in V_\bot$, we have
	\begin{align*}
		( R_N {\mathcal A}^{-1} f'[\hat{u}] v, \psi_i )_{H^1_0}
		= ( f'[\hat{u}] v, \psi_i )_{L^2} = ( v, \mathfrak{f}_i^{\sharp} )_{L^2} = ( \Aperp \mathfrak{f}_i^{\sharp}, v )_{H^1_0}.
	\end{align*}
	The left-hand side is equal to $({\bm D} {\bm x})_i$.
\end{Proof}

Next, for $C = - \Aperp f'[\hat{u}] |_{V_N}$, which is on the range side of $\Theta = C T^{-1} B$, we show that $C \varphi$ is represented as a linear combination of the $N$ functions $\Aperp \mathfrak{f}_i \in V_\bot$, which are independent of $\varphi \in V_N$.

\begin{Lem}[Representation on the range side]
	\label{lem:output}
	For $\varphi = \sum_i c_i \psi_i \in V_N$, we have
	$\Aperp f'[\hat{u}] \varphi = \sum_i c_i \Aperp \mathfrak{f}_i$.
\end{Lem}

\begin{Proof}
	The assertion follows from $f'[\hat{u}] \psi_i = \mathfrak{f}_i$ and the linearity of $\Aperp$.
\end{Proof}

For $v \in V_\bot$, let $T^{-1} R_N {\mathcal A}^{-1} f'[\hat{u}] v = \sum_i z_i \psi_i \in V_N$ and ${\bm z} := (z_i) \in {\mathbb R}^N$; then,
since ${\bm G} {\bm z} = {\bm D} {\bm x} = {\bm \gamma}_\bot$ by \eqref{eq:Tmat} and Lemma~\ref{lem:input}, we obtain
\begin{align}
	\label{eq:zvec}
	{\bm z} = {\bm G}^{-1} {\bm \gamma}_\bot.
\end{align}
Furthermore, by Lemma~\ref{lem:output}, $\Theta$ is given by
\begin{align}
	\label{eq:Thetaz}
	\Theta v = \sum_i z_i \, \Aperp \mathfrak{f}_i.
\end{align}
For a positive semidefinite matrix ${\bm M}$, we denote its positive semidefinite square root by ${\bm M}^{\frac{1}{2}}$.
Then, as in the following theorem, the norm of the second term is represented exactly in terms of matrices.

\begin{Thm}[Exact representation of the norm of the second term]
	\label{thm:exact}
	Define the Gram matrices of the complement components $\Aperp \mathfrak{f}_i$, $\Aperp \mathfrak{f}_i^{\sharp} \in V_\bot$ of the functions in \eqref{eq:eta} by
	\begin{align}
		\label{eq:X}
		({\bm X})_{ij} := ( \Aperp \mathfrak{f}_i, \Aperp \mathfrak{f}_j )_{H^1_0}, \qquad
		({\bm Y})_{ij} := ( \Aperp \mathfrak{f}_i^{\sharp}, \Aperp \mathfrak{f}_j^{\sharp} )_{H^1_0}.
	\end{align}
	Then ${\bm X}$ and ${\bm Y}$ are symmetric positive semidefinite, and, for ${\bm G}$ in \eqref{eq:DQG}, we have
	\begin{align}
		\label{eq:exact}
		\| \Theta \|_{\B(V_\bot)} = \| C T^{-1} B \|_{\B(V_\bot)} = \bigl\| {\bm X}^{\frac{1}{2}} {\bm G}^{-1} {\bm Y}^{\frac{1}{2}} \bigr\|_2.
	\end{align}
\end{Thm}

\begin{Proof}
	We equip ${\mathbb R}^N$ with the Euclidean inner product $(\cdot, \cdot)_2$ and define $\mathcal{K}_\bot, \mathcal{K}_\bot^{\sharp} : {\mathbb R}^N \rightarrow V_\bot$ by
	$\mathcal{K}_\bot {\bm c} := \sum_{i=1}^N c_i \Aperp \mathfrak{f}_i$, $\mathcal{K}_\bot^{\sharp} {\bm c} := \sum_{i=1}^N c_i \Aperp \mathfrak{f}_i^{\sharp}$ for
	${\bm c} = (c_1, \dots, c_N)^{\rm T} \in {\mathbb R}^N$.
	From \eqref{eq:X}, we have
	\begin{align*}
		\| \mathcal{K}_\bot {\bm c} \|_{H^1_0}^2
		&= \sum_{i=1}^N \sum_{j=1}^N c_i c_j ( \Aperp \mathfrak{f}_i, \Aperp \mathfrak{f}_j )_{H^1_0}
		= {\bm c}^{\rm T} {\bm X} {\bm c} = \| {\bm X}^{\frac{1}{2}} {\bm c} \|_2^2, \\
		\| \mathcal{K}_\bot^{\sharp} {\bm c} \|_{H^1_0}^2
		&= \sum_{i=1}^N \sum_{j=1}^N c_i c_j ( \Aperp \mathfrak{f}_i^{\sharp}, \Aperp \mathfrak{f}_j^{\sharp} )_{H^1_0}
		= {\bm c}^{\rm T} {\bm Y} {\bm c} = \| {\bm Y}^{\frac{1}{2}} {\bm c} \|_2^2,
	\end{align*}
	and hence
	\begin{align}
		\label{eq:Kiso}
		\| \mathcal{K}_\bot {\bm c} \|_{H^1_0} = \| {\bm X}^{\frac{1}{2}} {\bm c} \|_2, \qquad
		\| \mathcal{K}_\bot^{\sharp} {\bm c} \|_{H^1_0} = \| {\bm Y}^{\frac{1}{2}} {\bm c} \|_2.
	\end{align}
	For an arbitrary $v \in V_\bot$, consider ${\bm \gamma}_\bot$ determined from $v$ in Lemma~\ref{lem:input}.
	Let the adjoint $\mathcal{K}_\bot^{\sharp *} : V_\bot \rightarrow {\mathbb R}^N$ of $\mathcal{K}_\bot^{\sharp}$ be the operator satisfying
	$( \mathcal{K}_\bot^{\sharp} {\bm c}, v )_{H^1_0} = ( {\bm c}, \mathcal{K}_\bot^{\sharp *} v )_2$ for any ${\bm c}$.
	From this definition, and from the definition of $\mathcal{K}_\bot^{\sharp}$ and $({\bm \gamma}_\bot)_i = ( \Aperp \mathfrak{f}_i^{\sharp}, v )_{H^1_0}$, respectively, for any ${\bm c}$, we have
	\begin{align*}
		( \mathcal{K}_\bot^{\sharp} {\bm c}, v )_{H^1_0} = ( {\bm c}, \mathcal{K}_\bot^{\sharp *} v )_2 = {\bm c}^{\rm T} \mathcal{K}_\bot^{\sharp *} v,
	\end{align*}
	and
	\begin{align*}
		( \mathcal{K}_\bot^{\sharp} {\bm c}, v )_{H^1_0} = \sum_{i=1}^N c_i ( \Aperp \mathfrak{f}_i^{\sharp}, v )_{H^1_0} = {\bm c}^{\rm T} {\bm \gamma}_\bot.
	\end{align*}
	Hence, combining these two equations, we have ${\bm c}^{\rm T} {\bm \gamma}_\bot = {\bm c}^{\rm T} \mathcal{K}_\bot^{\sharp *} v$ for any ${\bm c}$, and therefore ${\bm \gamma}_\bot = \mathcal{K}_\bot^{\sharp *} v$.
	Using \eqref{eq:Thetaz}, the definition of $\mathcal{K}_\bot$, \eqref{eq:zvec}, and ${\bm \gamma}_\bot = \mathcal{K}_\bot^{\sharp *} v$ in this order, we have
	\begin{align*}
		\Theta v = \sum_{i=1}^N z_i \Aperp \mathfrak{f}_i = \mathcal{K}_\bot {\bm z} = \mathcal{K}_\bot {\bm G}^{-1} {\bm \gamma}_\bot = \mathcal{K}_\bot {\bm G}^{-1} \mathcal{K}_\bot^{\sharp *} v,
	\end{align*}
	and since $v \in V_\bot$ is arbitrary, we obtain $\Theta = \mathcal{K}_\bot {\bm G}^{-1} \mathcal{K}_\bot^{\sharp *}$.
	Using the first equation of \eqref{eq:Kiso}, the fact that the norm of an operator is equal to the norm of its adjoint, the second equation of \eqref{eq:Kiso}, and the fact that the matrix 2-norm is invariant under transposition in this order, we have
	\begin{align*}
		\| \Theta \|_{\B(V_\bot)}
		&= \| {\bm X}^{\frac{1}{2}} {\bm G}^{-1} \mathcal{K}_\bot^{\sharp *} \|_{\B(V_\bot, {\mathbb R}^N)}
		= \| \mathcal{K}_\bot^{\sharp} ( {\bm X}^{\frac{1}{2}} {\bm G}^{-1} )^{\rm T} \|_{\B({\mathbb R}^N, V_\bot)} \\
		&= \| {\bm Y}^{\frac{1}{2}} ( {\bm X}^{\frac{1}{2}} {\bm G}^{-1} )^{\rm T} \|_2
		= \| {\bm X}^{\frac{1}{2}} {\bm G}^{-1} ( {\bm Y}^{\frac{1}{2}} )^{\rm T} \|_2,
	\end{align*}
	and since ${\bm Y}^{\frac{1}{2}}$ is symmetric, we obtain \eqref{eq:exact}.
\end{Proof}

In \eqref{eq:exact}, ${\bm X}$ and ${\bm Y}$ cannot be obtained by a finite number of computations because they involve $\Aperp$.
Therefore, in the next subsection, we bound ${\bm X}$ and ${\bm Y}$ from above by computable matrices.

\subsection{Upper bound of the second term $\Theta$ by the hypercircle method}\label{subsec:upper-second}

In this subsection, we bound ${\bm X}$ and ${\bm Y}$ in Theorem~\ref{thm:exact} from above in the Loewner partial order using the hypercircle method.
For symmetric matrices ${\bm M}_1, {\bm M}_2$, we write
${\bm M}_1 \preceq {\bm M}_2$ if ${\bm M}_2 - {\bm M}_1$ is positive semidefinite, and we call this partial order the Loewner partial order.
Let $H(\mathrm{div}; \Omega) := \{ \sigma \in L^2(\Omega)^d ~|~ \mathrm{div}\, \sigma \in \Lt \}$, and
define the set of equilibrated fluxes for $\eta \in \Lt$ by
\begin{align}
	\label{eq:Sigma}
	H_{\eta}(\mathrm{div}; \Omega) := \{ \sigma \in H(\mathrm{div}; \Omega) ~|~ - \mathrm{div}\, \sigma = \eta \}.
\end{align}
Since $\nabla {\mathcal A}^{-1} \eta \in H_{\eta}(\mathrm{div}; \Omega)$, the set $H_{\eta}(\mathrm{div}; \Omega)$ is not empty.

\begin{Lem}[Prager--Synge identity \cite{prager1947approximations,synge1957hypercircle}, {\cite[(7)]{kikuchi2007remarks}}]
	\label{lem:flux}
	For $\eta \in \Lt$ and $\sigma \in H_{\eta}(\mathrm{div}; \Omega)$,
	$\sigma - \nabla {\mathcal A}^{-1} \eta$ is
	$L^2$-orthogonal to $\nabla \Hz := \{ \nabla v ~|~ v \in \Hz \}$, and
	\begin{align}
		\label{eq:PS}
		\| \sigma - \nabla v \|_{L^2}^2 = \| \nabla ( {\mathcal A}^{-1} \eta - v ) \|_{L^2}^2 + \| \sigma - \nabla {\mathcal A}^{-1} \eta \|_{L^2}^2
	\end{align}
	holds for any $v \in \Hz$.
\end{Lem}

\begin{Proof}
	For $v \in \Hz$, integration by parts and $- \mathrm{div}\, \sigma = \eta$ give
	$( \sigma, \nabla v )_{L^2} = ( \eta, v )_{L^2}$, and
	the definition of ${\mathcal A}$ gives $ ( \eta, v )_{L^2} = ( \nabla {\mathcal A}^{-1} \eta, \nabla v )_{L^2}$.
	Hence, we obtain $( \sigma - \nabla {\mathcal A}^{-1} \eta, \nabla v )_{L^2} = 0$.
	Since $\sigma - \nabla v = \nabla ( {\mathcal A}^{-1} \eta - v ) + ( \sigma - \nabla {\mathcal A}^{-1} \eta )$ and the first term is an element of $\nabla \Hz$, we obtain \eqref{eq:PS}.
\end{Proof}

Using Lemma~\ref{lem:flux}, we can bound ${\bm X}$ and ${\bm Y}$ from above by computable matrices.

\begin{Thm}[Estimate in the Loewner partial order]
	\label{thm:Y}
	For each $i$, take $\sigma_i \in H_{\mathfrak{f}_i}(\mathrm{div}; \Omega)$ and $\sigma_i^{\sharp} \in H_{\mathfrak{f}_i^{\sharp}}(\mathrm{div}; \Omega)$, and set
	\begin{align}
		\label{eq:Ydef}
		\begin{aligned}
			\zeta_i &:= \nabla R_N {\mathcal A}^{-1} \mathfrak{f}_i - \sigma_i, &
			\zeta_i^{\sharp} &:= \nabla R_N {\mathcal A}^{-1} \mathfrak{f}_i^{\sharp} - \sigma_i^{\sharp}, \\
			(\overline{\bm X})_{ij} &:= ( \zeta_i, \zeta_j )_{L^2}, &
			(\overline{\bm Y})_{ij} &:= ( \zeta_i^{\sharp}, \zeta_j^{\sharp} )_{L^2}.
		\end{aligned}
	\end{align}
	Then ${\bm X} \preceq \overline{\bm X}$ and ${\bm Y} \preceq \overline{\bm Y}$ hold.
\end{Thm}

\begin{Proof}
	We show ${\bm X} \preceq \overline{\bm X}$.
	For ${\bm c} \in {\mathbb R}^N$, set
	$\mathfrak{f}_{\bm c} := \sum_{i=1}^{N} c_i \mathfrak{f}_i$, $\sigma_{\bm c} := \sum_{i=1}^{N} c_i \sigma_i$,
	$\zeta_{\bm c} := \sum_{i=1}^{N} c_i \zeta_i$.
	From the definitions of $\overline{\bm X}$ and $\zeta_i$ in \eqref{eq:Ydef}, we have
	\begin{align*}
		{\bm c}^{\rm T} \overline{\bm X} {\bm c}
		= \sum_{i=1}^N \sum_{j=1}^N c_i c_j ( \zeta_i, \zeta_j )_{L^2}
		= \| \zeta_{\bm c} \|_{L^2}^2
		= \| \sigma_{\bm c} - \nabla R_N {\mathcal A}^{-1} \mathfrak{f}_{\bm c} \|_{L^2}^2.
	\end{align*}
	Since $\sigma_{\bm c} \in H_{\mathfrak{f}_{\bm c}}(\mathrm{div}; \Omega)$,
	using Lemma~\ref{lem:flux} with $\eta = \mathfrak{f}_{\bm c}$, $v = R_N {\mathcal A}^{-1} \mathfrak{f}_{\bm c}$ and
	using $( I - R_N ) {\mathcal A}^{-1} = \Aperp$, we see that the right-hand side of the above equation satisfies
	\begin{align}
		\| \sigma_{\bm c} - \nabla R_N {\mathcal A}^{-1} \mathfrak{f}_{\bm c} \|_{L^2}^2
		&= \| \nabla ( {\mathcal A}^{-1} \mathfrak{f}_{\bm c} - R_N {\mathcal A}^{-1} \mathfrak{f}_{\bm c} ) \|_{L^2}^2
		+ \| \sigma_{\bm c} - \nabla {\mathcal A}^{-1} \mathfrak{f}_{\bm c} \|_{L^2}^2 \nonumber \\
		&\ge \| \nabla ( I - R_N ) {\mathcal A}^{-1} \mathfrak{f}_{\bm c} \|_{L^2}^2
		= \| \Aperp \mathfrak{f}_{\bm c} \|_{H^1_0}^2. \label{eq:prof:LoewnerX}
	\end{align}
	Furthermore, from the definition \eqref{eq:X} of ${\bm X}$, we have
	\begin{align*}
		\| \Aperp \mathfrak{f}_{\bm c} \|_{H^1_0}^2
		= \sum_{i=1}^N \sum_{j=1}^N c_i c_j ( \Aperp \mathfrak{f}_i, \Aperp \mathfrak{f}_j )_{H^1_0}
		= {\bm c}^{\rm T} {\bm X} {\bm c},
	\end{align*}
	and hence ${\bm c}^{\rm T} {\bm X} {\bm c} \le {\bm c}^{\rm T} \overline{\bm X} {\bm c}$.
	Since ${\bm c}$ is arbitrary, we obtain ${\bm X} \preceq \overline{\bm X}$.
	Similarly, ${\bm Y} \preceq \overline{\bm Y}$ holds by the above proof with $\mathfrak{f}_i$, $\sigma_i$, $\zeta_i$ replaced by $\mathfrak{f}_i^{\sharp}$, $\sigma_i^{\sharp}$, $\zeta_i^{\sharp}$, respectively.
\end{Proof}

Theorem~\ref{thm:Y} is obtained by applying the identity of Lemma~\ref{lem:flux} to
arbitrary linear combinations of the $N$ right-hand sides.
The functions $R_N {\mathcal A}^{-1} \mathfrak{f}_i$ and $R_N {\mathcal A}^{-1} \mathfrak{f}_i^{\sharp}$ are finite element solutions in $V_N$, and
if $\sigma_i$ and $\sigma_i^{\sharp}$ are taken to be piecewise polynomials, then $\overline{\bm X}$ and $\overline{\bm Y}$ can be constructed by a finite number of operations, that is, on a computer.
In fact, let ${\bm F}$, ${\bm F}^{\sharp}$ be the matrices whose $i$-th columns are the coefficient vectors of $R_N {\mathcal A}^{-1} \mathfrak{f}_i$ and $R_N {\mathcal A}^{-1} \mathfrak{f}_i^{\sharp}$, respectively; then
${\bm D} {\bm F} = {\bm Q}$, ${\bm D} {\bm F}^{\sharp} = {\bm Q}^{\rm T}$ hold by the definition of the Galerkin method and \eqref{eq:Qeta}.
By the same integration by parts as in the proof of Lemma~\ref{lem:flux}, we have
$( \sigma_j, \nabla R_N {\mathcal A}^{-1} \mathfrak{f}_i )_{L^2} = ( \mathfrak{f}_j, R_N {\mathcal A}^{-1} \mathfrak{f}_i )_{L^2} = ( {\bm F}^{\rm T} {\bm Q} )_{ij} = ( {\bm F}^{\rm T} {\bm D} {\bm F} )_{ij}$,
and hence, expanding the inner products in \eqref{eq:Ydef}, we obtain
\begin{align*}
	(\overline{\bm X})_{ij} = ( \sigma_i, \sigma_j )_{L^2} - ( {\bm F}^{\rm T} {\bm D} {\bm F} )_{ij}, \qquad
	(\overline{\bm Y})_{ij} = ( \sigma_i^{\sharp}, \sigma_j^{\sharp} )_{L^2} - ( {\bm F}^{\sharp \rm T} {\bm D} {\bm F}^{\sharp} )_{ij}.
\end{align*}
The matrix $\overline{\bm Y}$ is obtained similarly by replacing ${\bm Q}$ with ${\bm Q}^{\rm T}$.

The only source of error in the estimate of Theorem~\ref{thm:Y} is the term $\| \sigma_{\bm c} - \nabla {\mathcal A}^{-1} \mathfrak{f}_{\bm c} \|_{L^2}^2$ dropped in the inequality \eqref{eq:prof:LoewnerX}.
Therefore, the accuracy of $\overline{\bm X}$ in Theorem~\ref{thm:Y} depends on the choice of $\sigma_i$.
Since $\mathfrak{f}_i$ belongs to the finite-dimensional space $X_M$ by assumption (A3),
if we take a finite-dimensional subspace $\Lambda \subset H(\mathrm{div}; \Omega)$ such that $\mathrm{div}\, \Lambda \supset X_M$, then
$H_{\mathfrak{f}_i}(\mathrm{div}; \Omega) \cap \Lambda \neq \emptyset$ holds.\footnote{For a general right-hand side without assuming (A3), one uses a flux for the right-hand side obtained by projecting $\mathfrak{f}_i$ onto $\mathrm{div}\, \Lambda$, and a term for the error of the projection is added \cite{kikuchi2007remarks,liu2026hypercircle}.}
For a single right-hand side, it is known that
$\| \sigma - \nabla {\mathcal A}^{-1} \mathfrak{f}_i \|_{L^2}$ is minimized when the element of $H_{\mathfrak{f}_i}(\mathrm{div}; \Omega) \cap \Lambda$ with the minimal $L^2$ norm, that is, the mixed finite element solution, is chosen as the flux \cite[(15) and Theorem~1]{kikuchi2007remarks}.
If each $\sigma_i$ is chosen as the mixed finite element solution, then, by the linearity of $\mathrm{div}$, $\sigma_{\bm c} = \sum_i c_i \sigma_i$ is the mixed finite element solution for $\mathfrak{f}_{\bm c}$, and hence
the term dropped in \eqref{eq:prof:LoewnerX} is minimized for any ${\bm c}$.
That is, the mixed finite element solution is the best choice of $\sigma_i$. The same holds for $\sigma_i^{\sharp}$ if $\Lambda$ is taken such that $\mathrm{div}\, \Lambda \supset X_M^{\sharp}$.
Next, we present a concrete choice of $\Lambda$.
Let $P_q({\mathcal T}_h)$ be the space of piecewise polynomials of degree $q$ on the mesh ${\mathcal T}_h$ of $\Omega$ that are discontinuous across elements, and let $X_M, X_M^{\sharp} \subset P_q({\mathcal T}_h)$.
In this case, as $\Lambda$, we may choose the Raviart--Thomas space $RT_q$ of degree $q$ on ${\mathcal T}_h$ without constraints on the normal component on the boundary.
Indeed, $\mathrm{div}\, RT_q = P_q({\mathcal T}_h)$ holds \cite[Chapter~III, (3.58), (3.67), (3.68), (3.73)]{brezzi1991mixed}.

To apply the estimate in the Loewner partial order of Theorem~\ref{thm:Y} to the estimate of the 2-norm in \eqref{eq:exact}, we present a well-known result in linear algebra.
The following lemma states a property that holds for general matrices and does not depend on the preceding arguments.

\begin{Lem}[Relation between the Loewner partial order and monotonicity in the 2-norm \cite{horn2013matrix}]
	\label{lem:mono}
	Let ${\bm M} \in {\mathbb R}^{N \times N}$ be an arbitrary matrix, and let
	${\bm 0} \preceq {\bm X}_1 \preceq {\bm X}_2$, ${\bm 0} \preceq {\bm Y}_1 \preceq {\bm Y}_2$.
	Then
	$\| {\bm X}_1^{\frac{1}{2}} {\bm M} {\bm Y}_1^{\frac{1}{2}} \|_2 \le \| {\bm X}_2^{\frac{1}{2}} {\bm M} {\bm Y}_2^{\frac{1}{2}} \|_2$
	holds.
\end{Lem}

\begin{Proof}
	By the definition of the matrix 2-norm, we have
	\begin{align*}
		\| {\bm X}_1^{\frac{1}{2}} {\bm M} {\bm Y}_1^{\frac{1}{2}} \|_2^2
		= \lambda_{\max}( {\bm Y}_1^{\frac{1}{2}} {\bm M}^{\rm T} {\bm X}_1 {\bm M} {\bm Y}_1^{\frac{1}{2}} ).
	\end{align*}
	Moreover, from ${\bm X}_1 \preceq {\bm X}_2$ and the fact that the Loewner partial order is preserved under congruence transformations, we have ${\bm Y}_1^{\frac{1}{2}} {\bm M}^{\rm T} {\bm X}_1 {\bm M} {\bm Y}_1^{\frac{1}{2}} \preceq  {\bm Y}_1^{\frac{1}{2}} {\bm M}^{\rm T} {\bm X}_2 {\bm M} {\bm Y}_1^{\frac{1}{2}}$.
	Furthermore, since $\lambda_{\max}$ is monotone with respect to the Loewner partial order by \cite[Corollary~7.7.4(c)]{horn2013matrix}, we have
	\begin{align*}
		\lambda_{\max}({\bm Y}_1^{\frac{1}{2}} {\bm M}^{\rm T} {\bm X}_1 {\bm M} {\bm Y}_1^{\frac{1}{2}}) \le  \lambda_{\max}({\bm Y}_1^{\frac{1}{2}} {\bm M}^{\rm T} {\bm X}_2 {\bm M} {\bm Y}_1^{\frac{1}{2}}).
	\end{align*}
	For any matrix ${\bm Z}$, if ${\bm Z}^{\rm T} {\bm Z} {\bm v} = \lambda {\bm v}$, $\lambda \neq 0$, then ${\bm Z} {\bm v} \neq {\bm 0}$ and ${\bm Z} {\bm Z}^{\rm T} ( {\bm Z} {\bm v} ) = \lambda {\bm Z} {\bm v}$; hence
	the nonzero eigenvalues of the positive semidefinite matrices ${\bm Z}^{\rm T} {\bm Z}$ and ${\bm Z} {\bm Z}^{\rm T}$ coincide, and $\lambda_{\max}( {\bm Z}^{\rm T} {\bm Z} ) = \lambda_{\max}( {\bm Z} {\bm Z}^{\rm T} )$ holds.
	Setting ${\bm Z} :=  {\bm X}_2^{\frac{1}{2}} {\bm M} {\bm Y}_1^{\frac{1}{2}}$, we have
	\begin{align*}
		\lambda_{\max}({\bm Y}_1^{\frac{1}{2}} {\bm M}^{\rm T} {\bm X}_2 {\bm M} {\bm Y}_1^{\frac{1}{2}}) &= \lambda_{\max}({\bm Z}^{\rm T} {\bm Z} ) \\
		 &= \lambda_{\max}({\bm Z} {\bm Z}^{\rm T} ) \\
		 &= \lambda_{\max}({\bm X}_2^{\frac{1}{2}} {\bm M} {\bm Y}_1 {\bm M}^{\rm T} {\bm X}_2^{\frac{1}{2}}).
	\end{align*}
	Similarly, using ${\bm Y}_1 \preceq {\bm Y}_2$, the fact that the Loewner partial order is preserved under congruence transformations, and the monotonicity of $\lambda_{\max}$ with respect to the Loewner partial order, we have
	\begin{align*}
		\lambda_{\max}({\bm X}_2^{\frac{1}{2}} {\bm M} {\bm Y}_1 {\bm M}^{\rm T} {\bm X}_2^{\frac{1}{2}}) &\le \lambda_{\max}({\bm X}_2^{\frac{1}{2}} {\bm M} {\bm Y}_2 {\bm M}^{\rm T} {\bm X}_2^{\frac{1}{2}}).
	\end{align*}
	Hence, setting ${\bm Z}' :=  {\bm X}_2^{\frac{1}{2}} {\bm M} {\bm Y}_2^{\frac{1}{2}}$, we have
	\begin{align*}
		\lambda_{\max}({\bm X}_2^{\frac{1}{2}} {\bm M} {\bm Y}_2 {\bm M}^{\rm T} {\bm X}_2^{\frac{1}{2}}) &= \lambda_{\max}({\bm Z}' {\bm Z}'^{\rm T} ) \\
		 &= \lambda_{\max}({\bm Z}'^{\rm T} {\bm Z}' ) \\
		 &= \lambda_{\max}( {\bm Y}_2^{\frac{1}{2}} {\bm M}^{\rm T} {\bm X}_2 {\bm M} {\bm Y}_2^{\frac{1}{2}} ).
	\end{align*}
	Therefore, we obtain
	\begin{align*}
		\| {\bm X}_1^{\frac{1}{2}} {\bm M} {\bm Y}_1^{\frac{1}{2}} \|_2^2 &\le \lambda_{\max}({\bm X}_2^{\frac{1}{2}} {\bm M} {\bm Y}_2 {\bm M}^{\rm T} {\bm X}_2^{\frac{1}{2}}) \\
		&= \lambda_{\max}( {\bm Y}_2^{\frac{1}{2}} {\bm M}^{\rm T} {\bm X}_2 {\bm M} {\bm Y}_2^{\frac{1}{2}} ) = \| {\bm X}_2^{\frac{1}{2}} {\bm M} {\bm Y}_2^{\frac{1}{2}} \|_2^2.
	\end{align*}
\end{Proof}

Since Lemma~\ref{lem:mono} requires neither symmetry nor definiteness of ${\bm M}$, it can be applied to \eqref{eq:exact}, which contains the nonsymmetric ${\bm G}^{-1}$.
From Theorem~\ref{thm:exact}, Theorem~\ref{thm:Y}, and Lemma~\ref{lem:mono}, a computable upper bound of $\| \Theta \|_{\B(V_\bot)}$ is obtained as follows.

\begin{Thm}[Computable upper bound of the second term]
	\label{thm:bound}
	For ${\bm G}$ in \eqref{eq:DQG} and $\overline{\bm X}$, $\overline{\bm Y}$ defined by \eqref{eq:Ydef} from $\sigma_i \in H_{\mathfrak{f}_i}(\mathrm{div}; \Omega)$, $\sigma_i^{\sharp} \in H_{\mathfrak{f}_i^{\sharp}}(\mathrm{div}; \Omega)$, we have
	\begin{align}
		\label{eq:bound}
		\| \Theta \|_{\B(V_\bot)} = \| C T^{-1} B \|_{\B(V_\bot)} \le \bigl\| \overline{\bm X}^{\frac{1}{2}} {\bm G}^{-1} \overline{\bm Y}^{\frac{1}{2}} \bigr\|_2.
	\end{align}
	Moreover, $\bigl\| \overline{\bm X}^{\frac{1}{2}} {\bm G}^{-1} \overline{\bm Y}^{\frac{1}{2}} \bigr\|_2$ satisfies the condition on $\beta$ in Theorem~\ref{lem:coercive}.
	In particular, if $\sigma_i$, $\sigma_i^{\sharp}$ are taken to be the mixed finite element solutions, then $\bigl\| \overline{\bm X}^{\frac{1}{2}} {\bm G}^{-1} \overline{\bm Y}^{\frac{1}{2}} \bigr\|_2$ is minimal among the choices of $\sigma_i \in H_{\mathfrak{f}_i}(\mathrm{div}; \Omega) \cap \Lambda$, $\sigma_i^{\sharp} \in H_{\mathfrak{f}_i^{\sharp}}(\mathrm{div}; \Omega) \cap \Lambda$.
\end{Thm}

\subsection{Estimate of the norm of the inverse operator}

We give an upper bound of $\| F'[\hat{u}]^{-1} \|_{\B(H^{-1}, H^1_0)}$ from upper bounds of the norms of $T^{-1}$, $T^{-1} B$, $C T^{-1}$ that appear in the entries of the matrix on the right-hand side of Corollary~\ref{thm:Linv}, and
express these norms using Gram matrices.
Let $\tau_T$, $\tau_{TB}$, $\tau_{CT}$ be constants satisfying
\begin{align}
	\label{eq:taubeta}
	\| T^{-1} \|_{\B(V_N)} \le \tau_T, \qquad
	 \| T^{-1} B \|_{\B(V_\bot, V_N)} \le \tau_{TB}, \qquad
	\| C T^{-1} \|_{\B(V_N, V_\bot)} \le \tau_{CT}.
\end{align}
Then, noting that $\| S^{-1} \|_{\B(V_\bot)}\le 1/(1 - \kappa_{\rm LM})$ holds by Theorem~\ref{lem:coercive} and \eqref{def:kappaLM} and that the 2-norm of a nonnegative matrix is monotone with respect to its entries, we immediately obtain the following from Corollary~\ref{thm:Linv}.

\begin{Cor}[Upper bound of the norm of the inverse operator]
	\label{thm:Finv}
	Let $\tau_T$, $\tau_{TB}$, $\tau_{CT}$ be the constants in \eqref{eq:taubeta}, and assume (A1)--(A3).
	If $\kappa_{\rm LM}$ in \eqref{def:kappaLM} is less than $1$, then $F'[\hat{u}]$ is bijective, and
	\begin{align}
		\label{eq:linv}
		\| F'[\hat{u}]^{-1} \|_{\B(H^{-1}, H^1_0)} \le \ell := \left\| \begin{pmatrix}
			\tau_T + \dfrac{\tau_{TB} \tau_{CT}}{1 - \kappa_{\rm LM}} & \dfrac{\tau_{TB}}{1 - \kappa_{\rm LM}} \\[2ex]
			\dfrac{\tau_{CT}}{1 - \kappa_{\rm LM}} & \dfrac{1}{1 - \kappa_{\rm LM}}
		\end{pmatrix} \right\|_2
	\end{align}
	holds.
\end{Cor}

In addition, the estimates in \eqref{eq:taubeta} are obtained as follows by arguments similar to those in Sections~\ref{subsec:explicit-second} and~\ref{subsec:upper-second}.
\begin{Lem}[Norms of $T^{-1}$, $T^{-1} B$, $C T^{-1}$]
	For ${\bm D}$, ${\bm G}$ in \eqref{eq:DQG}, ${\bm X}$, ${\bm Y}$ in \eqref{eq:X}, and $\overline{\bm X}$, $\overline{\bm Y}$ defined by \eqref{eq:Ydef} from $\sigma_i \in H_{\mathfrak{f}_i}(\mathrm{div}; \Omega)$, $\sigma_i^{\sharp} \in H_{\mathfrak{f}_i^{\sharp}}(\mathrm{div}; \Omega)$, we have
	\begin{align}
		\label{eq:TBC}
		\begin{aligned}
			\| T^{-1} \|_{\B(V_N)} &= \bigl\| {\bm D}^{\frac{1}{2}} {\bm G}^{-1} {\bm D}^{\frac{1}{2}} \bigr\|_2, \\
			\| T^{-1} B \|_{\B(V_\bot, V_N)} &= \bigl\| {\bm D}^{\frac{1}{2}} {\bm G}^{-1} {\bm Y}^{\frac{1}{2}} \bigr\|_2
			\le \bigl\| {\bm D}^{\frac{1}{2}} {\bm G}^{-1} \overline{\bm Y}^{\frac{1}{2}} \bigr\|_2, \\
			\| C T^{-1} \|_{\B(V_N, V_\bot)} &= \bigl\| {\bm X}^{\frac{1}{2}} {\bm G}^{-1} {\bm D}^{\frac{1}{2}} \bigr\|_2
			\le \bigl\| \overline{\bm X}^{\frac{1}{2}} {\bm G}^{-1} {\bm D}^{\frac{1}{2}} \bigr\|_2.
		\end{aligned}
	\end{align}
\end{Lem}

\begin{Proof}
	Define $\mathcal{K}_D : {\mathbb R}^N \rightarrow V_N$ by $\mathcal{K}_D {\bm c} := \sum_{i=1}^N c_i \psi_i$ for ${\bm c} = (c_1, \dots, c_N)^{\rm T} \in {\mathbb R}^N$.
	From the definition \eqref{eq:DQG} of ${\bm D}$, we have
	\begin{align*}
		\| \mathcal{K}_D {\bm c} \|_{H^1_0}^2
		= \sum_{i=1}^N \sum_{j=1}^N c_i c_j ( \psi_i, \psi_j )_{H^1_0}
		= {\bm c}^{\rm T} {\bm D} {\bm c} = \| {\bm D}^{\frac{1}{2}} {\bm c} \|_2^2.
	\end{align*}
	The adjoint $\mathcal{K}_D^{*} : V_N \rightarrow {\mathbb R}^N$ of $\mathcal{K}_D$ is the operator satisfying
	$( \mathcal{K}_D {\bm c}, \varphi )_{H^1_0} = ( {\bm c}, \mathcal{K}_D^{*} \varphi )_2$ for any ${\bm c}$ and $\varphi \in V_N$.
	From $( \mathcal{K}_D {\bm c}, \mathcal{K}_D {\bm d} )_{H^1_0} = {\bm c}^{\rm T} {\bm D} {\bm d}$, we have $\mathcal{K}_D^{*} \mathcal{K}_D = {\bm D}$.

	First, we represent each operator as a product of a matrix and $\mathcal{K}_D$, $\mathcal{K}_\bot$, $\mathcal{K}_\bot^{\sharp}$.
	Let $\phi_N = \mathcal{K}_D {\bm p} \in V_N$ and set $T^{-1} \phi_N = \mathcal{K}_D {\bm q}$; then ${\bm D} {\bm p} = {\bm G} {\bm q}$ holds by \eqref{eq:Tmat}. Hence, we have
	\begin{align*}
		T^{-1} \phi_N = \mathcal{K}_D {\bm G}^{-1} {\bm D} {\bm p}
		= \mathcal{K}_D {\bm G}^{-1} \mathcal{K}_D^{*} \mathcal{K}_D {\bm p}
		= \mathcal{K}_D {\bm G}^{-1} \mathcal{K}_D^{*} \phi_N,
	\end{align*}
	and we obtain $T^{-1} = \mathcal{K}_D {\bm G}^{-1} \mathcal{K}_D^{*}$.
	For $v \in V_\bot$, as in the derivation of \eqref{eq:zvec}, the coefficient vector of $- T^{-1} B v$ is ${\bm G}^{-1} {\bm \gamma}_\bot$, and
	${\bm \gamma}_\bot = \mathcal{K}_\bot^{\sharp *} v$ holds by the proof of Theorem~\ref{thm:exact}.
	Hence, we obtain $T^{-1} B = - \mathcal{K}_D {\bm G}^{-1} \mathcal{K}_\bot^{\sharp *}$.
	Furthermore, since
	$C T^{-1} \phi_N = - \mathcal{K}_\bot {\bm G}^{-1} {\bm D} {\bm p} = - \mathcal{K}_\bot {\bm G}^{-1} \mathcal{K}_D^{*} \phi_N$ by Lemma~\ref{lem:output},
	we obtain $C T^{-1} = - \mathcal{K}_\bot {\bm G}^{-1} \mathcal{K}_D^{*}$.

	Next, we compute the norms.
	As in the proof of Theorem~\ref{thm:exact}, using $\| \mathcal{K}_D {\bm c} \|_{H^1_0} = \| {\bm D}^{\frac{1}{2}} {\bm c} \|_2$ and \eqref{eq:Kiso},
	the fact that the norm of an operator is equal to the norm of its adjoint, and the fact that the matrix 2-norm is invariant under transposition together with the symmetry of ${\bm D}^{\frac{1}{2}}$, ${\bm X}^{\frac{1}{2}}$, ${\bm Y}^{\frac{1}{2}}$ in this order, we obtain
	\begin{align*}
		\| T^{-1} \|_{\B(V_N)}
		&= \| {\bm D}^{\frac{1}{2}} {\bm G}^{-1} \mathcal{K}_D^{*} \|_{\B(V_N, {\mathbb R}^N)}
		= \| \mathcal{K}_D ( {\bm D}^{\frac{1}{2}} {\bm G}^{-1} )^{\rm T} \|_{\B({\mathbb R}^N, V_N)}
		\\
		&= \| {\bm D}^{\frac{1}{2}} ( {\bm D}^{\frac{1}{2}} {\bm G}^{-1} )^{\rm T} \|_2
		= \| {\bm D}^{\frac{1}{2}} {\bm G}^{-1} {\bm D}^{\frac{1}{2}} \|_2, \\
		\| T^{-1} B \|_{\B(V_\bot, V_N)}
		&= \| {\bm D}^{\frac{1}{2}} {\bm G}^{-1} \mathcal{K}_\bot^{\sharp *} \|_{\B(V_\bot, {\mathbb R}^N)}
		= \| \mathcal{K}_\bot^{\sharp} ( {\bm D}^{\frac{1}{2}} {\bm G}^{-1} )^{\rm T} \|_{\B({\mathbb R}^N, V_\bot)}
		\\
		&= \| {\bm Y}^{\frac{1}{2}} ( {\bm D}^{\frac{1}{2}} {\bm G}^{-1} )^{\rm T} \|_2
		= \| {\bm D}^{\frac{1}{2}} {\bm G}^{-1} {\bm Y}^{\frac{1}{2}} \|_2, \\
		\| C T^{-1} \|_{\B(V_N, V_\bot)}
		&= \| {\bm X}^{\frac{1}{2}} {\bm G}^{-1} \mathcal{K}_D^{*} \|_{\B(V_N, {\mathbb R}^N)}
		= \| \mathcal{K}_D ( {\bm X}^{\frac{1}{2}} {\bm G}^{-1} )^{\rm T} \|_{\B({\mathbb R}^N, V_N)}
		\\
		&= \| {\bm D}^{\frac{1}{2}} ( {\bm X}^{\frac{1}{2}} {\bm G}^{-1} )^{\rm T} \|_2
		= \| {\bm X}^{\frac{1}{2}} {\bm G}^{-1} {\bm D}^{\frac{1}{2}} \|_2.
	\end{align*}
	The inequalities follow from ${\bm X} \preceq \overline{\bm X}$ and ${\bm Y} \preceq \overline{\bm Y}$ in Theorem~\ref{thm:Y} and Lemma~\ref{lem:mono}.
\end{Proof}

\section{Verification of the existence of a solution}\label{sec:existence}

In this paper, we verify the existence of a solution using the convergence theorem for the simplified Newton-like method of Sekine--Nakao--Oishi \cite[Theorem~1]{sekine2021software} in the following form, rewritten for the case of $\Hz$ and $H^{-1}(\Omega)$ with $\tilde{L}^{-1} = F'[\hat{u}]^{-1}$.

\subsection{Simplified Newton-like method and estimate of $K$}

\begin{Thm}[Convergence theorem for the simplified Newton-like method {\cite[Theorem~1]{sekine2021software}}]
	\label{thm:newton}
	Let $F : \Hz \rightarrow H^{-1}(\Omega)$ be a continuously Fr\'echet differentiable operator, and
	let $\hat{u} \in \Hz$. Assume that $F'[\hat{u}]$ is bijective.
	Let $\eta > 0$ be a constant satisfying
	\begin{align}
		\label{eq:etadef}
		\| F'[\hat{u}]^{-1} F(\hat{u}) \|_{H^1_0} \le \eta.
	\end{align}
	Let $K > 0$ be a constant satisfying
	\begin{align}
		\label{eq:Kdef}
		\| F'[\hat{u}]^{-1} ( F'[\hat{u}] - F'[\hat{u} + v] ) \|_{\B(\Hz)} \le K \| v \|_{H^1_0},
		\qquad \forall v \in \bar{B}(0, 2\eta),
	\end{align}
	where $\bar{B}(a, r) := \{ v \in \Hz : \| v - a \|_{H^1_0} \le r \}$. If $2K\eta < 1$, then there exists $u^*$ with $F(u^*) = 0$ satisfying
	\begin{align}
		\| u^* - \hat{u} \|_{H^1_0} \le \frac{1 - \sqrt{1 - 2K\eta}}{K},
		\nonumber
	\end{align}
	and $u^*$ is unique in $\bar{B}(\hat{u}, 2\eta)$.
\end{Thm}

As for $K$, since $F'[\hat{u}]^{-1}$ on the left-hand side of \eqref{eq:Kdef} acts not on a specific residual but on the operator $F'[\hat{u}] - F'[\hat{u} + v]$ for all $v$ satisfying $\| v \|_{H^1_0} \le 2\eta$, we estimate $K$ by separating the norms.
Since the convection term cancels by \eqref{eq:Fprime}, for $\ell$ in Corollary~\ref{thm:Finv}, we have
\begin{align}
	\| F'[\hat{u}]^{-1} ( F'[\hat{u}] - F'[\hat{u} + v] ) \|_{\B(\Hz)} \le \ell \, \| g'[\hat{u} + v] - g'[\hat{u}] \|_{\B(\Hz, H^{-1})},
	\nonumber
\end{align}
and a constant $K$ satisfying
\begin{align}
	\label{eq:Kbound}
	\ell \, \| g'[\hat{u} + v] - g'[\hat{u}] \|_{\B(\Hz, H^{-1})} \le K \| v \|_{H^1_0},
	\qquad \forall v \in \bar{B}(0, 2\eta)
\end{align}
satisfies \eqref{eq:Kdef}.

We show how to estimate $\| g'[\hat{u} + v] - g'[\hat{u}] \|_{\B(\Hz, H^{-1})}$ when $g$ is a polynomial. Let $C_{s,2}$, $C_{s,4}$ be Sobolev embedding constants satisfying
\begin{align}
	\label{eq:embedconst}
	\| v \|_{L^2} \le C_{s,2} \| v \|_{H^1_0}, \qquad
	\| v \|_{L^4} \le C_{s,4} \| v \|_{H^1_0}, \qquad \forall v \in \Hz.
\end{align}
The constant $C_{s,2}$ can be bounded from above by \cite{liu2015framework}, and $C_{s,4}$ by \cite[Corollary~A.2]{tanaka2017sharp}.
For example, when $g$ is the polynomial of degree at most $3$
\begin{align}
	\label{eq:gpoly}
	g(u) = c_0 + c_1 u + c_2 u^2 + c_3 u^3, \qquad c_0, c_1, c_2, c_3 \in {\mathbb R},
\end{align}
the variation of the derivative of the nonlinear term can be estimated in the following form, which is the estimate in \cite[Section~5]{takayasu2013verified} rewritten for the case of \eqref{eq:gpoly}.

\begin{Lem}[Variation of the derivative of the nonlinear term {\cite[Section~5]{takayasu2013verified}}]
	\label{lem:lip}
	Let $g$ be given by \eqref{eq:gpoly}. For any $v, w \in \Hz$, we have
	\begin{align}
		\begin{aligned}
			& \| ( g'[\hat{u} + v] - g'[\hat{u}] ) w \|_{H^{-1}} \\
			\le{} & \bigl(  2 | c_2 | C_{s,4}^2 C_{s,2}  + 3 | c_3 | ( 2 \| \hat{u} \|_{L^4} + C_{s,4} \| v \|_{H^1_0} ) C_{s,4}^3 \bigr) \| v \|_{H^1_0} \| w \|_{H^1_0}.
		\end{aligned}
	\end{align}
\end{Lem}

\begin{Proof}
	We have $( g'[\hat{u} + v] - g'[\hat{u}] ) w = 2 c_2 v w + 3 c_3 ( 2 \hat{u} + v ) v w$.
	For $\varphi \in \Hz$, H\"older's inequality and \eqref{eq:embedconst} give
	\begin{align*}
		( v w, \varphi )_{L^2} \le \| v \|_{L^4} \| w \|_{L^4} \| \varphi \|_{L^2}
		\le C_{s,4}^2 C_{s,2} \| v \|_{H^1_0} \| w \|_{H^1_0} \| \varphi \|_{H^1_0}
	\end{align*}
	and
	\begin{align*}
		( ( 2 \hat{u} + v ) v w, \varphi )_{L^2} &\le \| 2 \hat{u} + v \|_{L^4} \| v \|_{L^4} \| w \|_{L^4} \| \varphi \|_{L^4} \\
		&\le ( 2 \| \hat{u} \|_{L^4} + C_{s,4} \| v \|_{H^1_0} ) C_{s,4}^3 \| v \|_{H^1_0} \| w \|_{H^1_0} \| \varphi \|_{H^1_0}.
	\end{align*}
	The assertion follows from the definition of the norm of $H^{-1}(\Omega)$.
\end{Proof}

By Lemma~\ref{lem:lip}, \eqref{eq:Kbound} is satisfied with
\begin{align}
	\label{eq:Kpoly}
	K := \ell \bigl( 2 | c_2 | C_{s,4}^2 C_{s,2} + 3 | c_3 | ( 2 \| \hat{u} \|_{L^4} + 2 C_{s,4} \eta ) C_{s,4}^3 \bigr).
\end{align}

On the other hand, $\eta$ is computed by applying Theorem~\ref{thm:gauss} directly to the residual.

\subsection{Estimate of the norm $\eta$ of the Newton correction}
\label{subsec:eta}

To obtain $\eta$ in Theorem~\ref{thm:newton}, if the norm $\| F'[\hat{u}]^{-1} F(\hat{u}) \|_{H^1_0}$ is bounded by the product $\| F'[\hat{u}]^{-1} \|_{\B(H^{-1}, H^1_0)} \| F(\hat{u}) \|_{H^{-1}}$, the norm of $T^{-1}$ is multiplied by the norm of the whole of $F(\hat{u})$, which results in an overestimate.
Therefore, we substitute ${\mathcal A}^{-1} F(\hat{u})$ for $\mathfrak{g}$ in Theorem~\ref{thm:gauss} and estimate so that $T^{-1}$ acts only on the residual $R_N {\mathcal A}^{-1} F(\hat{u})$ of the finite-dimensional part \cite{sekine2020schur}.
Let $\delta_T$, $\delta_{CT}$, $\delta_\bot$ be constants satisfying
\begin{align}
	\label{eq:epsdef}
	\begin{aligned}
		&\| T^{-1} R_N {\mathcal A}^{-1} F(\hat{u}) \|_{H^1_0} \le \delta_T, \\
		&\| C T^{-1} R_N {\mathcal A}^{-1} F(\hat{u}) \|_{H^1_0} \le \delta_{CT}, \\
		&\| \Aperp F(\hat{u}) \|_{H^1_0} \le \delta_\bot.
	\end{aligned}
\end{align}
The constant $\delta_T$ is about as large as the residual of the Galerkin equation for $\hat{u}$.
Then, from Theorem~\ref{thm:gauss} and the fact that $\| S^{-1} \|_{\B(V_\bot)} \le 1/(1 - \kappa_{\rm LM})$ holds for $\kappa_{\rm LM}$ in \eqref{def:kappaLM}, we obtain the following.

\begin{Cor}[Upper bound of the norm of the Newton correction]
	\label{thm:eta}
	Let $\delta_T$, $\delta_{CT}$, $\delta_\bot$ be the constants in \eqref{eq:epsdef} and $\tau_{TB}$ the constant in \eqref{eq:taubeta}, and assume (A1)--(A3).
	If $\kappa_{\rm LM}$ in \eqref{def:kappaLM} is less than $1$, then
	\begin{align}
		\label{eq:etabound}
		\| F'[\hat{u}]^{-1} F(\hat{u}) \|_{H^1_0} \le \eta  := \sqrt{ \left( \delta_T + \frac{\tau_{TB} ( \delta_{CT} + \delta_\bot )}{1 - \kappa_{\rm LM}} \right)^2
		+ \left( \frac{\delta_{CT} + \delta_\bot}{1 - \kappa_{\rm LM}} \right)^2 }
	\end{align}
	holds.
\end{Cor}

\begin{Proof}
	Set $\phi := F'[\hat{u}]^{-1} F(\hat{u}) = L^{-1} {\mathcal A}^{-1} F(\hat{u})$.
	By Theorem~\ref{thm:gauss}, we have
	$R_N \phi = T^{-1} R_N {\mathcal A}^{-1} F(\hat{u}) - T^{-1} B S^{-1} ( \Aperp F(\hat{u}) - C T^{-1} R_N {\mathcal A}^{-1} F(\hat{u}) )$ and
	$(I - R_N) \phi = S^{-1} ( \Aperp F(\hat{u}) - C T^{-1} R_N {\mathcal A}^{-1} F(\hat{u}) )$.
	By (A2) and Theorem~\ref{lem:coercive}, $T$ and $S$ are bijective, and since $\| S^{-1} ( \Aperp F(\hat{u}) - C T^{-1} R_N {\mathcal A}^{-1} F(\hat{u}) ) \|_{H^1_0} \le ( \delta_\bot + \delta_{CT} ) / ( 1 - \kappa_{\rm LM} )$,
	we obtain $\| R_N \phi \|_{H^1_0} \le \delta_T + \tau_{TB} ( \delta_{CT} + \delta_\bot ) / ( 1 - \kappa_{\rm LM} )$ and
	$\| (I - R_N) \phi \|_{H^1_0} \le ( \delta_{CT} + \delta_\bot ) / ( 1 - \kappa_{\rm LM} )$.
	The assertion follows from $\| \phi \|_{H^1_0}^2 = \| R_N \phi \|_{H^1_0}^2 + \| (I - R_N) \phi \|_{H^1_0}^2$.
\end{Proof}

Next, we obtain the three constants in \eqref{eq:epsdef} in order.
First, we obtain $\delta_T$. Let $\hat{u} = \sum_i \hat{u}_i \psi_i \in V_N$, and define ${\bm r} \in {\mathbb R}^N$ by
\begin{align}
	r_i := ( \hat{u}, \psi_i )_{H^1_0} - ( f(\hat{u}), \psi_i )_{L^2}.
\end{align}
By (A1), $f(\hat{u}) \in \Lt$ holds.
The coefficient vector of $R_N {\mathcal A}^{-1} F(\hat{u})$ is ${\bm D}^{-1} {\bm r}$.
Let ${\bm y} := {\bm G}^{-1} {\bm r}$ for ${\bm G}$ in \eqref{eq:DQG}; then,
by \eqref{eq:Tmat}, the coefficient vector of $T^{-1} R_N {\mathcal A}^{-1} F(\hat{u})$ is
${\bm G}^{-1} {\bm D} {\bm D}^{-1} {\bm r} = {\bm y}$, and hence
\begin{align}
	\label{eq:epsN}
	\| T^{-1} R_N {\mathcal A}^{-1} F(\hat{u}) \|_{H^1_0} = \sqrt{ {\bm y}^{\rm T} {\bm D} {\bm y} }.
\end{align}
Therefore, it suffices to take $\delta_T$ to be an upper bound of $\sqrt{ {\bm y}^{\rm T} {\bm D} {\bm y} }$.

Next, we obtain $\delta_{CT}$. The result of applying $C$ to $T^{-1} R_N {\mathcal A}^{-1} F(\hat{u})$ can be bounded from above as follows using $\overline{\bm X}$ in Theorem~\ref{thm:Y}.

\begin{Lem}[Complement component of the residual of the finite-dimensional part]
	\label{lem:epsC}
	For $\overline{\bm X}$ in \eqref{eq:Ydef}, we have
	\begin{align}
		\| C T^{-1} R_N {\mathcal A}^{-1} F(\hat{u}) \|_{H^1_0} \le \sqrt{ {\bm y}^{\rm T} \overline{\bm X} {\bm y} }.
	\end{align}
\end{Lem}

\begin{Proof}
	By Lemma~\ref{lem:output}, we have
	\begin{align*}
		C T^{-1} R_N {\mathcal A}^{-1} F(\hat{u}) = - \sum_i y_i \Aperp \mathfrak{f}_i, \qquad
		\Bigl\| \sum_i y_i \Aperp \mathfrak{f}_i \Bigr\|_{H^1_0}^2 = {\bm y}^{\rm T} {\bm X} {\bm y}.
	\end{align*}
	The assertion follows from Theorem~\ref{thm:Y}.
\end{Proof}

Therefore, it suffices to take $\delta_{CT}$ to be an upper bound of $\sqrt{ {\bm y}^{\rm T} \overline{\bm X} {\bm y} }$.

Finally, we obtain $\delta_\bot$. Since $\hat{u} \in V_N$, we have
$\Aperp F(\hat{u}) = (I - R_N) \hat{u} - \Aperp f(\hat{u}) = - \Aperp f(\hat{u})$.
Therefore, taking $\sigma_f \in H_{f(\hat{u})}(\mathrm{div}; \Omega)$ in \eqref{eq:Sigma} and
using Lemma~\ref{lem:flux} for the right-hand side $f(\hat{u})$ and $v = R_N {\mathcal A}^{-1} f(\hat{u})$,
we obtain the well-known estimate of the hypercircle method \cite[(8)]{kikuchi2007remarks}
\begin{align}
	\label{eq:delta}
	\| \Aperp F(\hat{u}) \|_{H^1_0}
	\le \| \nabla R_N {\mathcal A}^{-1} f(\hat{u}) - \sigma_f \|_{L^2}.
\end{align}
The right-hand side of \eqref{eq:delta} can also be written in terms of matrices as in Section~\ref{subsec:upper-second}.
Indeed, letting ${\bm k}_f$ be the coefficient vector of $R_N {\mathcal A}^{-1} f(\hat{u})$, we have
$( \sigma_f, \nabla R_N {\mathcal A}^{-1} f(\hat{u}) )_{L^2} = ( f(\hat{u}), R_N {\mathcal A}^{-1} f(\hat{u}) )_{L^2} = {\bm k}_f^{\rm T} {\bm D} {\bm k}_f$ by integration by parts and the definition of the Galerkin method, and hence
$\| \nabla R_N {\mathcal A}^{-1} f(\hat{u}) - \sigma_f \|_{L^2}^2 = \| \sigma_f \|_{L^2}^2 - {\bm k}_f^{\rm T} {\bm D} {\bm k}_f$.
Therefore, it suffices to take $\delta_\bot$ to be an upper bound of $\sqrt{ \| \sigma_f \|_{L^2}^2 - {\bm k}_f^{\rm T} {\bm D} {\bm k}_f }$.
When $f(\hat{u}) \in \mathrm{div}\, \Lambda$, as $\sigma_f$, we choose the mixed finite element solution in $\Lambda$, in the same way as $\sigma_i$ in Theorem~\ref{thm:Y} of Section~\ref{subsec:upper-second} \cite[(15) and Theorem~1]{kikuchi2007remarks}.

\section{Numerical experiments}\label{sec:numerical}

In this section, we present the results of verifying the bijectivity and the existence of a solution by the method of this paper.
For the computations, we use the interval arithmetic of the C++ kv library \cite{kashiwagikv} and the VCP library \cite{sekine2021software} and perform verified numerical computations that take rounding errors into account.
The programs used for the computations and the computed results are available at \url{https://github.com/koutasekine/schur-coercivity-hypercircle}.
The values in this section are shown rounded to four significant digits, upward for upper bounds and downward for lower bounds.

\subsection{Setting of the problem and discretization}\label{subsec:setting}

In \eqref{eq:problem}, let $b$ be a polynomial of degree one satisfying $\mathrm{div}\, b = 0$, and let $g(u) = u^2$.
Let ${\mathcal T}_h$ be a triangulation of $\Omega$ whose maximum edge length is $h$,
let $V_h^k$ be the Lagrange finite element space of continuous piecewise polynomials of degree $k$ on ${\mathcal T}_h$, and set $V_N := V_h^k \cap \Hz$.

First, we show that assumptions (A1) and (A3) hold in the above setting.
Assumption (A1) is satisfied by taking $f'[\hat{u}]^{*} \phi_N = - b \cdot \nabla \phi_N + 2 \hat{u} \phi_N$, owing to the boundedness of $\hat{u} \in V_N$ and integration by parts.
Next, assumption (A3) is satisfied by taking
$P_q({\mathcal T}_h)$ as $X_M = X_M^{\sharp}$, since $\mathfrak{f}_i$, $\mathfrak{f}_i^{\sharp}$ are polynomials of degree at most $q := 2k$ on each element.
Moreover, $f(\hat{u}) = b \cdot \nabla \hat{u} + \hat{u}^2$ is also a polynomial of degree at most $q$ on each element.
We therefore use $RT_q$ as $\Lambda$ in Section~\ref{subsec:upper-second}.
In this case, $f(\hat{u}) \in \mathrm{div}\, \Lambda$, which is used in the estimate of $\delta_\bot$ in Section~\ref{subsec:eta}, also holds because $\mathrm{div}\, RT_q = P_q({\mathcal T}_h)$.

\subsection{Square domain}\label{subsec:square}

In this subsection, we consider the problem
\begin{align}
	\label{eq:square}
	\left\{ \begin{array}{ll}
		-\Delta u = b \cdot \nabla u + u^2 & \mbox{in} ~ \Omega := (0,1)^2, \\
		u = 0 & \mbox{on} ~ \partial \Omega
	\end{array} \right.
\end{align}
with the convection field $b(x,y) := \frac{27}{4} ( -y + 1/2, \, x - 1/2 )^{\rm T}$.
For this problem, we compare the performance of the proposed method with the criteria of Watanabe--Kinoshita--Nakao \cite{watanabe2020improvements}.

\begin{figure}[t]
	\centering
	\includegraphics[width=0.40\linewidth]{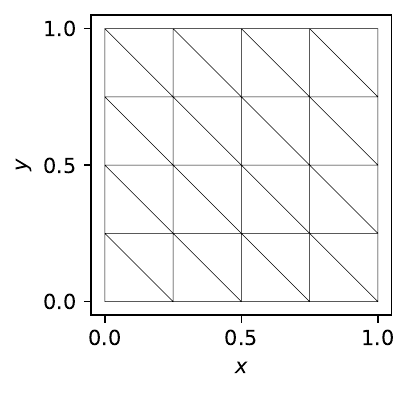}
	\hspace{0.05\linewidth}
	\includegraphics[width=0.40\linewidth]{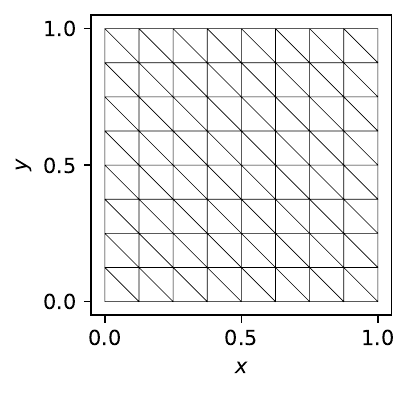}
	\caption{Triangulations of the square domain (left: $h = \sqrt{2}/4$, right: $h = \sqrt{2}/8$).}
	\label{fig:mesh-square}
\end{figure}

\begin{figure}[t]
	\centering
	\includegraphics[width=0.48\linewidth]{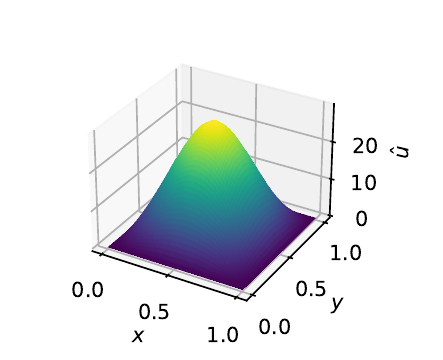}
	\caption{$\hat{u}$ for $k = 2$, $h = \sqrt{2}/8$ on the square domain.}
	\label{fig:square}
\end{figure}

We use the two triangulations with $h = \sqrt{2}/4$ and $h = \sqrt{2}/8$ shown in Fig.~\ref{fig:mesh-square}.
Together with the degree $k$ of the Lagrange finite elements, we consider the three discretizations $(k, h) = (2, \sqrt{2}/4), (2, \sqrt{2}/8), (3, \sqrt{2}/4)$.
The approximate solution $\hat{u} \in V_N$ is obtained by solving the Galerkin equation by Newton's method from the initial guess in which all degrees of freedom are set to $40$.
As an example of the approximate solutions, $\hat{u}$ for $k = 2$, $h = \sqrt{2}/8$ is shown in Fig.~\ref{fig:square}.
For all the discretizations, $\| \hat{u} \|_{L^\infty}$ is approximately between $29.3$ and $29.7$.
Note that, by interval arithmetic, $\langle F'[\hat{u}] \hat{u}, \hat{u} \rangle \le -3466 < 0$ holds for all the discretizations, and hence $F'[\hat{u}]$ is not coercive.

To show the effectiveness of the proposed method, we compare the estimates of the first term $\Xi$ and the second term $\Theta$ with those of the existing method of Watanabe--Kinoshita--Nakao \cite{watanabe2020improvements}.
The existing method bounds $\| \Xi \|_{\B(V_\bot)}$ and $\| \Theta \|_{\B(V_\bot)}$ in \eqref{eq:neumann} from above, whereas the proposed method bounds $\nu$ and $\beta$ in Theorem~\ref{lem:coercive} from above.
We define the matrices ${\bm E}$, ${\bm L}$ by $({\bm E})_{ij} := ( \mathfrak{f}_i, \mathfrak{f}_j )_{L^2}$, $({\bm L})_{ij} := ( \psi_j, \psi_i )_{L^2}$ and, using ${\bm G}$ in \eqref{eq:DQG}, set
\begin{align}\label{def:rhoLD}
	\begin{aligned}
		\rho_L &:= \bigl\| {\bm E}^{\frac{1}{2}} {\bm G}^{-1} {\bm L}^{\frac{1}{2}} \bigr\|_2, \qquad
		\rho_D := \bigl\| {\bm E}^{\frac{1}{2}} {\bm G}^{-1} {\bm D}^{\frac{1}{2}} \bigr\|_2, \\
		\overline{C}_1^{\sharp} &:= \| b \|_{L^\infty} + C_{s,2} \| \mathrm{div}\, b \|_{L^\infty} + C_{s,2} \| g'[\hat{u}] \|_{\B(L^2)}.
	\end{aligned}
\end{align}
Using $\overline{C}_2$ in \eqref{eq:C2}, the two sufficient conditions of \cite[Theorems~4 and~5]{watanabe2020improvements} applied to $F'[\hat{u}]$ can be written as
\begin{align}\label{def:kappaLD}
	\kappa_L := C_h \overline{C}_2 + C_h \overline{C}_2 \rho_L < 1, \qquad
	\kappa_D := C_h \overline{C}_2 + C_h^2 \overline{C}_1^{\sharp} \rho_D < 1.
\end{align}
Both of them estimate the first term $\Xi$ by $C_h \overline{C}_2$ and the second term $\Theta$ by
$C_h \overline{C}_2 \rho_L$ or $C_h^2 \overline{C}_1^{\sharp} \rho_D$.

The constants that are determined only by the domain $\Omega$ and the convection field $b$, independently of the discretization, are as follows.
We have $\| b \|_{L^\infty} = 27 / (4 \sqrt{2}) \le 4.773$, and the upper bounds of the constants in \eqref{eq:embedconst} are $C_{s,2} \le 0.2251$, $C_{s,4} \le 0.3184$.

\begin{table}[t]
	\centering
	\caption{Estimates of the first term $\Xi$. The proposed method uses $C_h^2 \gamma$ in Theorem~\ref{thm:firstfield}, and
	the existing method uses $\| \Xi \|_{\B(V_\bot)} \le C_h \overline{C}_2$.}
	\label{tab:first}
	\begin{tabular}{cccccccc}
		\toprule
		\multirow{2}{*}{$k$} & \multirow{2}{*}{$h$} & \multirow{2}{*}{$N$} & \multirow{2}{*}{$C_h$} & \multirow{2}{*}{$\overline{C}_2$} & \multirow{2}{*}{$\gamma$} & Proposed & Existing \cite{watanabe2020improvements} \\
		& & & & & & $C_h^2 \gamma$ & $C_h \overline{C}_2$ \\
		\midrule
		2 & $\sqrt{2}/4$ & 49  & 0.09287 & 10.30 & 59.44 & 0.5126 & 0.9559 \\
		2 & $\sqrt{2}/8$ & 225 & 0.04673 & 7.513 & 58.63 & 0.1280 & 0.3510 \\
		3 & $\sqrt{2}/4$ & 121 & 0.08464 & 9.773 & 59.08 & 0.4232 & 0.8272 \\
		\bottomrule
	\end{tabular}
\end{table}

Table~\ref{tab:first} shows the results for the first term $\Xi$.
The first term $C_h \overline{C}_2$ of the existing method \eqref{def:kappaLD} was about $0.35$ to $0.96$.
In contrast, $C_h^2 \gamma$ of the proposed method was smaller than $C_h \overline{C}_2$ of the existing method for all the discretizations.
Therefore, $C_h^2 \gamma$ was adopted as $\nu$ in Theorem~\ref{thm:firstfield}.
Moreover, when $h$ was halved from $\sqrt{2}/4$ to $\sqrt{2}/8$ for $k = 2$, $C_h$ was almost halved from $0.09287$ to $0.04673$.
Since $\gamma$ hardly changes, $C_h^2 \gamma$ of the proposed method decreased from $0.5126$ to $0.1280$, that is, to about $1/4$.
On the other hand, $C_h \overline{C}_2$ of the existing method decreased from $0.9559$ to $0.3510$ and did not decrease to about $1/4$.
The difference in the rates of decrease of $C_h^2 \gamma$ and $C_h \overline{C}_2$ is due to the fact that $C_h \overline{C}_2$ of the existing method contains $\| b \|_{L^\infty}$ and is of order $C_h$, whereas
$\| b \|_{L^\infty}$ does not appear in $C_h^2 \gamma$, the estimate of the numerical range by the Lax--Milgram theorem in the proposed method, which is of order $C_h^2$.

\begin{table}[t]
	\centering
	\caption{Estimates of the second term $\| \Theta \|_{\B(V_\bot)}$. The proposed method takes $\beta$ as $\bigl\| \overline{\bm X}^{\frac{1}{2}} {\bm G}^{-1} \overline{\bm Y}^{\frac{1}{2}} \bigr\|_2$.
	For the existing method, $C_h \overline{C}_2 \rho_L$ and $C_h^2 \overline{C}_1^{\sharp} \rho_D$ are the second terms of $\kappa_L$ and $\kappa_D$.}
	\label{tab:theta}
	\begin{tabular}{cccccccc}
		\toprule
		\multirow{2}{*}{$k$} & \multirow{2}{*}{$h$} & Proposed & \multirow{2}{*}{$\rho_L$} & \multirow{2}{*}{$\rho_D$} & \multirow{2}{*}{$\overline{C}_1^{\sharp}$} & \multicolumn{2}{c}{Existing \cite{watanabe2020improvements}} \\
		\cmidrule(lr){7-8}
		& & $\beta$ & & & & $C_h \overline{C}_2 \rho_L$ & $C_h^2 \overline{C}_1^{\sharp} \rho_D$ \\
		\midrule
		2 & $\sqrt{2}/4$ & 0.02822  & 2.140 & 12.95 & 18.16 & 2.045  & 2.027  \\
		2 & $\sqrt{2}/8$ & 0.003115 & 2.148 & 13.01 & 17.97 & 0.7536 & 0.5103 \\
		3 & $\sqrt{2}/4$ & 0.003703 & 2.148 & 13.00 & 18.07 & 1.777  & 1.683  \\
		\bottomrule
	\end{tabular}
\end{table}

Table~\ref{tab:theta} shows the results for the second term $\Theta$.
The second terms $C_h \overline{C}_2 \rho_L$ and $C_h^2 \overline{C}_1^{\sharp} \rho_D$ of the existing method \eqref{def:kappaLD} were about $0.5$ to $2$ and exceeded $1$ for some discretizations.
In contrast, $\beta$ of the proposed method was at most $3 \times 10^{-2}$ in all cases and was smaller, by more than one order of magnitude, than the smaller of the two estimates of the existing method for all the discretizations.
Moreover, when $h$ was halved for $k = 2$, since $\overline{C}_1^{\sharp}$ and $\rho_D$ hardly change, $C_h^2 \overline{C}_1^{\sharp} \rho_D$ of the existing method decreased from $2.027$ to $0.5103$, that is, to about $1/4$ in accordance with $C_h^2$.
On the other hand, $\beta$ of the proposed method decreased from $0.02822$ to $0.003115$, that is, to about $1/9$.
The difference in the rates of decrease of $\beta$ and $C_h^2 \overline{C}_1^{\sharp} \rho_D$ is due to the fact that the existing method uses the projection error constant $C_h$, which is the constant of an a priori error estimate, whereas $\beta$ of the proposed method is obtained without involving $C_h$ at all by using the a posteriori error estimate of the hypercircle method.
The degree of overestimation of $\beta$ is confirmed in \ref{app:lower} by comparison with a lower bound.

\begin{table}[t]
	\centering
	\caption{Criteria for the bijectivity of the Schur complement $S$. For the proposed method, the values are $\nu$, $\beta$, and $\kappa_{\rm LM} = \nu + \beta$ in \eqref{def:kappaLM};
	for the existing method, they are the terms of $\kappa_D$, the smaller of the two criteria of \cite{watanabe2020improvements}. If the sum is less than $1$, then $S$ is bijective.}
	\label{tab:bij}
	\begin{tabular}{cccccccc}
		\toprule
		\multirow{2}{*}{$k$} & \multirow{2}{*}{$h$} & \multicolumn{2}{c}{First term $\Xi$} & \multicolumn{2}{c}{Second term $\Theta$} & \multicolumn{2}{c}{Sum} \\
		\cmidrule(lr){3-4} \cmidrule(lr){5-6} \cmidrule(lr){7-8}
		& & Proposed & \cite{watanabe2020improvements} & Proposed & \cite{watanabe2020improvements} & Proposed & \cite{watanabe2020improvements} \\
		\midrule
		2 & $\sqrt{2}/4$ & 0.5126 & 0.9559 & 0.02822  & 2.027  & 0.5408 & 2.983  \\
		2 & $\sqrt{2}/8$ & 0.1280 & 0.3510 & 0.003115 & 0.5103 & 0.1311 & 0.8613 \\
		3 & $\sqrt{2}/4$ & 0.4232 & 0.8272 & 0.003703 & 1.683  & 0.4269 & 2.510  \\
		\bottomrule
	\end{tabular}
\end{table}

Table~\ref{tab:bij} shows the results of the criteria for the bijectivity of the Schur complement separately for the first and second terms.
For the existing method, the estimate of the second term was larger than the estimate of the first term for all the discretizations, and the dominant term was the estimate of the second term.
As for the sum, $\kappa_D$ was less than $1$ only for $k = 2$, $h = \sqrt{2}/8$, and $\kappa_L$ was not less than $1$ for any of the discretizations.
For the proposed method, the estimate of the second term decreased significantly owing to the a posteriori error estimate, which is the second novelty, as shown in Table~\ref{tab:theta}, and the dominant term shifted to the estimate of the first term.
The estimate of the first term, which became the dominant term, decreased owing to the estimate of the numerical range by the Lax--Milgram theorem, which is the first novelty, as shown in Table~\ref{tab:first}.
As a result, $\kappa_{\rm LM}$ in \eqref{def:kappaLM} was verified to be less than $1$ for all the discretizations, and the bijectivity of $S$ was proved by Theorem~\ref{lem:coercive}.
Moreover, the nonsingularity of ${\bm G}$ was also verified, and the bijectivity of $T$ was proved.
Therefore, the bijectivity of $F'[\hat{u}]$ was proved by Theorem~\ref{thm:gauss}.

\begin{table}[t]
	\centering
	\caption{Verification of the existence of a solution by Theorem~\ref{thm:newton}.}
	\label{tab:exist}
	\footnotesize
	\tabcolsep=2.65pt
	\begin{tabular}{cccccccccccc}
		\toprule
		\multirow{3}{*}{$k$} & \multirow{3}{*}{$h$} & \multicolumn{3}{c}{\eqref{eq:epsdef}} & \eqref{eq:Sinv} & \multicolumn{3}{c}{\eqref{eq:taubeta}} & \eqref{eq:linv} & \eqref{eq:etabound} & Thm.~\ref{thm:newton} \\
		\cmidrule(lr){3-5} \cmidrule(lr){7-9}
		& & $\delta_\bot$ & $\delta_T$ & $\delta_{CT}$ & $1/(1 - \kappa_{\rm LM})$ & $\tau_T$ & $\tau_{TB}$ & $\tau_{CT}$ & $\ell$ & $\eta$ & $2K\eta$ \\
		& & & {\scriptsize $\times 10^{-12}$} & {\scriptsize $\times 10^{-13}$} & & & {\scriptsize $\times 10^{-2}$} & {\scriptsize $\times 10^{-2}$} & & & \\
		\midrule
		2 & $\sqrt{2}/4$ & 4.115 & 3.326 & 2.404 & 2.178 & 2.577 & 28.53 & 28.49 & 3.150 & 9.317 & 2.679 \\
		2 & $\sqrt{2}/8$ & 1.116 & 17.27 & 4.462 & 1.151 & 2.589 & 9.295 & 9.303 & 2.607 & 1.290 & 0.3068 \\
		3 & $\sqrt{2}/4$ & 0.6789 & 10.60 & 3.053 & 1.745 & 2.588 & 8.497 & 8.503 & 2.626 & 1.189 & 0.2849 \\
		\bottomrule
	\end{tabular}
\end{table}

Table~\ref{tab:exist} shows the results of the verification of the existence of a solution using Theorem~\ref{thm:newton}.
For $k = 2$, $h = \sqrt{2}/8$ and for $k = 3$, $h = \sqrt{2}/4$, the condition $2K\eta < 1$ held, and the existence of a weak solution $u^*$ satisfying
\begin{align}
	\begin{aligned}
		\| u^* - \hat{u} \|_{H^1_0} & \le 1.408 \quad (k = 2, ~ h = \sqrt{2}/8), \\
		\| u^* - \hat{u} \|_{H^1_0} & \le 1.289 \quad (k = 3, ~ h = \sqrt{2}/4)
	\end{aligned}
\end{align}
was proved by Theorem~\ref{thm:newton}.
On the other hand, for $k = 2$, $h = \sqrt{2}/4$, we had $2K\eta = 2.679 \ge 1$, and the existence was not proved.

\subsection{L-shaped domain}\label{subsec:lshape}

In this subsection, we show that the method of this paper can also be used for a nonconvex domain.
We consider the same equation as in Section~\ref{subsec:square},
\begin{align}
	\label{eq:lshape}
	\left\{ \begin{array}{ll}
		-\Delta u = b \cdot \nabla u + u^2 & \mbox{in} ~ \Omega := (0,1)^2 \setminus [1/2, 1]^2, \\
		u = 0 & \mbox{on} ~ \partial \Omega
	\end{array} \right.
\end{align}
with the domain $(0,1)^2 \setminus [1/2, 1]^2$ and the convection field $b(x,y) := \frac{27}{4} ( -y + 1/2, \, x - 1/2 )^{\rm T}$.
For this problem, we compare the performance of the proposed method with the criteria of Watanabe--Kinoshita--Nakao \cite{watanabe2020improvements}.

\begin{figure}[t]
	\centering
	\includegraphics[width=0.40\linewidth]{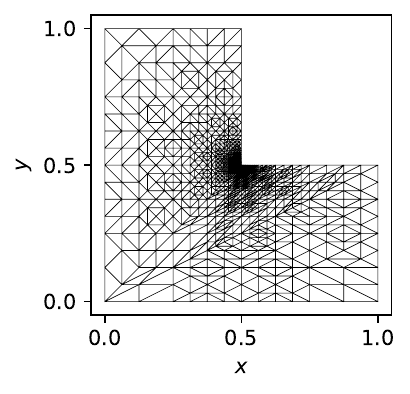}
	\hspace{0.05\linewidth}
	\includegraphics[width=0.48\linewidth]{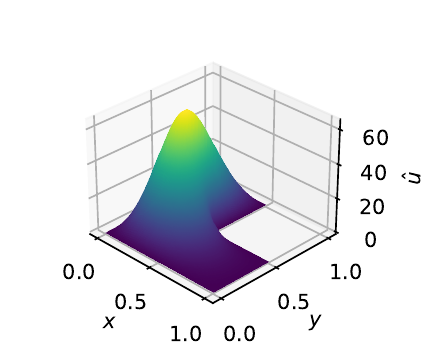}
	\caption{Triangulation of the L-shaped domain (left) and $\hat{u}$ for $k = 3$ (right).}
	\label{fig:lshape}
\end{figure}

As the triangulation, we use the one with $2900$ elements obtained by refining the uniform triangulation with $h = \sqrt{5}/16$ toward the re-entrant corner $(1/2, 1/2)$ in $8$ layers with ratio $1/2$.
The triangulation used is shown on the left of Fig.~\ref{fig:lshape}.
The degree of the Lagrange finite elements is $k = 3$.
In this case, the dimension of $V_N$ is $N = 12910$.
The approximate solution $\hat{u} \in V_N$ is obtained by solving the Galerkin equation by Newton's method.
As the initial guess, we use the interpolation of the solution obtained on the uniform triangulation with $h = \sqrt{5}/8$ from the initial guess in which all degrees of freedom are set to $27$.
The obtained approximate solution $\hat{u}$ is shown on the right of Fig.~\ref{fig:lshape}.
The value of $\| \hat{u} \|_{L^\infty}$ is approximately $64.7$.
Note that, by interval arithmetic, $\langle F'[\hat{u}] \hat{u}, \hat{u} \rangle \le -18940 < 0$ holds, and hence $F'[\hat{u}]$ is not coercive.

The constants that are determined only by the domain $\Omega$ and the convection field $b$, independently of the discretization, are as follows.
We have $\| b \|_{L^\infty} = 27 / (4 \sqrt{2}) \le 4.773$, and the upper bounds of the constants in \eqref{eq:embedconst} are $C_{s,2} \le 0.1612$, $C_{s,4} \le 0.2963$.

The upper bounds of the projection error constant $C_h$, $\overline{C}_2$ in \eqref{eq:C2}, $\gamma$ in \eqref{eq:gamma}, $C_h^2 \gamma$ in Theorem~\ref{thm:firstfield}, and the first term $C_h \overline{C}_2$ of the existing method \eqref{def:kappaLD}, which are used in the estimate of the first term $\Xi$, were
\begin{align*}
	C_h \le 0.04137, \quad
	\overline{C}_2 \le 10.13, \quad
	\gamma \le 129.5, \quad
	C_h^2 \gamma \le 0.2215, \enspace
	C_h \overline{C}_2 \le 0.4189.
\end{align*}
The upper bounds of $\beta$ in Theorem~\ref{thm:bound}, $\rho_L$, $\rho_D$, $\overline{C}_1^{\sharp}$ in \eqref{def:rhoLD}, and the second terms $C_h \overline{C}_2 \rho_L$, $C_h^2 \overline{C}_1^{\sharp} \rho_D$ of the existing method \eqref{def:kappaLD}, which are used in the estimate of the second term $\Theta$, were
\begin{align*}
	& \beta \le 8.311 \times 10^{-4}, \quad
	\rho_L \le 13.56, \quad
	\rho_D \le 111.5, \quad
	\overline{C}_1^{\sharp} \le 25.64, \\
	& C_h \overline{C}_2 \rho_L \le 5.679, \quad
	C_h^2 \overline{C}_1^{\sharp} \rho_D \le 4.890.
\end{align*}
The upper bounds of the sums, $\kappa_{\rm LM}$ in \eqref{def:kappaLM} and $\kappa_L$, $\kappa_D$ in \eqref{def:kappaLD}, were
\begin{align*}
	\kappa_{\rm LM} \le 0.2223, \quad
	\kappa_L \le 6.098, \quad
	\kappa_D \le 5.309.
\end{align*}
As a result, for the proposed method, $\kappa_{\rm LM}$ was verified to be less than $1$, and the bijectivity of $S$ was proved by Theorem~\ref{lem:coercive}.
Moreover, the nonsingularity of ${\bm G}$ was also verified, and the bijectivity of $T$ was proved.
Therefore, the bijectivity of $F'[\hat{u}]$ was proved by Theorem~\ref{thm:gauss}.
On the other hand, for the two criteria of the existing method \eqref{def:kappaLD}, neither $\kappa_L$ nor $\kappa_D$ was less than $1$, and the bijectivity could not be proved.

As the results of the verification of the existence of a solution using Theorem~\ref{thm:newton}, the upper bounds of $\delta_\bot$, $\delta_T$, $\delta_{CT}$ in \eqref{eq:epsdef}, $1/(1 - \kappa_{\rm LM})$ in \eqref{eq:Sinv}, $\tau_T$, $\tau_{TB}$, $\tau_{CT}$ in \eqref{eq:taubeta}, $\ell$ in \eqref{eq:linv}, $\eta$ in \eqref{eq:etabound}, and $2K\eta$ were
\begin{align*}
	& \delta_\bot \le 0.3142, \quad
	\delta_T \le 2.169 \times 10^{-8}, \quad
	\delta_{CT} \le 5.694 \times 10^{-11}, \\
	& \frac{1}{1 - \kappa_{\rm LM}} \le 1.286, \quad
	\tau_T \le 12.91, \quad
	\tau_{TB} \le 0.03448, \quad
	\tau_{CT} \le 0.02914, \\
	& \ell \le 12.91, \quad
	\eta \le 0.4042, \quad
	2K\eta \le 0.2953,
\end{align*}
and $2K\eta < 1$ held.
Therefore, the existence of a weak solution $u^*$ satisfying $\| u^* - \hat{u} \|_{H^1_0} \le 0.4395$ was proved by Theorem~\ref{thm:newton}.

\section{Conclusion}

In this paper, we proposed a computer-assisted method for proving the bijectivity of the linearized operator for elliptic partial differential equations with a convection term.
We reduced the bijectivity of the linearized operator to the bijectivity of the Schur complement on the complement and improved the sufficient condition for the bijectivity of the Schur complement in two ways.
First, we replaced the norm estimate based on the Neumann series by a coercivity estimate based on the Lax--Milgram theorem.
As a result, without assuming coercivity of the linearized operator itself, the estimate of the direct action on the complement was kept of the order of the square of the projection error constant even with the convection term, as shown in Theorem~\ref{thm:firstfield}.
Second, by Theorem~\ref{thm:bound}, we bounded the norm of the action through the finite-dimensional part from above by
an a posteriori error estimate of the hypercircle method with Raviart--Thomas spaces, without using the projection error constant.
Using these estimates in Theorem~\ref{thm:newton}, we proved the existence of a solution.
In the numerical experiments, both the bijectivity and the existence of a solution were proved for a discretization of the square domain and for the nonconvex L-shaped domain, for each of which the existing method could not prove the bijectivity.
For the three-dimensional decagonal prism domain, as shown in \ref{app:decaprism}, the bijectivity was proved by the proposed method for a discretization for which the existing method could not prove the bijectivity, but the existence of a solution was not proved.
For the discretization of the decagonal prism domain, the upper bound of $\| \Aperp F(\hat{u}) \|_{H^1_0}$ in \eqref{eq:epsdef} did not become small, namely $\delta_\bot \le 10.31$, and the condition $2K\eta < 1$ of Theorem~\ref{thm:newton} was not satisfied.
To prove the existence of a solution for problems in which $\delta_\bot$ cannot be made sufficiently small, a fundamental reconsideration of the framework of the existence verification is considered to be necessary.

\appendix
\renewcommand{\theThm}{\Alph{section}.\arabic{Thm}}
\section{Lower bound of the norm $\| \Theta \|_{\B(V_\bot)}$ of the second term}
\label{app:lower}

In this appendix, to confirm the degree of overestimation of the upper bound in Theorem~\ref{thm:bound},
we estimate a lower bound of $\| \Theta \|_{\B(V_\bot)}$.
Take $q$ such that $V_h^{k} \cap \Hz \subset V_h^{q} \cap \Hz$, and for $\varphi_1, \cdots, \varphi_m \in V_h^{q} \cap \Hz \cap V_\bot$, set
\begin{align}
	\label{eq:lowerdef}
	({\bm Q}_\bot)_{si} := ( \mathfrak{f}_i, \varphi_s )_{L^2}, \qquad
	({\bm Q}_\bot^{\sharp})_{si} := ( \mathfrak{f}_i^{\sharp}, \varphi_s )_{L^2}, \qquad
	({\bm D}_\bot)_{st} := ( \varphi_t, \varphi_s )_{H^1_0}.
\end{align}
The linear independence of $\{ \varphi_s \}$ is not assumed.

\begin{Thm}[Computable lower bound of the second term]
	\label{thm:lower}
	For any $\epsilon > 0$, set
	\begin{align}
		\underline{\bm X} := {\bm Q}_\bot^{\rm T} ( {\bm D}_\bot + \epsilon I_m )^{-1} {\bm Q}_\bot, \qquad
		\underline{\bm Y} := {\bm Q}_\bot^{\sharp \rm T} ( {\bm D}_\bot + \epsilon I_m )^{-1} {\bm Q}_\bot^{\sharp}.
	\end{align}
	Then, for ${\bm X}$, ${\bm Y}$ in \eqref{eq:X}, $\underline{\bm X} \preceq {\bm X}$ and $\underline{\bm Y} \preceq {\bm Y}$ hold.
	Furthermore, for ${\bm G}$ in \eqref{eq:DQG}, we have
	\begin{align}
		\label{eq:lowerbound}
		\bigl\| \underline{\bm X}^{\frac{1}{2}} {\bm G}^{-1} \underline{\bm Y}^{\frac{1}{2}} \bigr\|_2
		\le \| \Theta \|_{\B(V_\bot)}.
	\end{align}
\end{Thm}

\begin{Proof}
	We show $\underline{\bm Y} \preceq {\bm Y}$.
	For ${\bm c} \in {\mathbb R}^N$, ${\bm d} \in {\mathbb R}^m$, using $\mathfrak{f}_i^{\sharp}$ in \eqref{eq:eta}, set
	$\mathfrak{f}_{\bm c}^{\sharp} := \sum_{i=1}^{N} c_i \mathfrak{f}_i^{\sharp}$, $\varphi := \sum_{s=1}^{m} d_s \varphi_s$.
	Since $\varphi \in V_\bot$ follows from $\varphi_s \in V_\bot$, using the definition of ${\bm Q}_\bot^{\sharp}$ in \eqref{eq:lowerdef} and $\Aperp = ( I - R_N ) {\mathcal A}^{-1}$ in this order, we have
	\begin{align*}
		{\bm c}^{\rm T} {\bm Q}_\bot^{\sharp \rm T} {\bm d}
		= \sum_{i=1}^{N} \sum_{s=1}^{m} c_i d_s ( \mathfrak{f}_i^{\sharp}, \varphi_s )_{L^2}
		= ( \mathfrak{f}_{\bm c}^{\sharp}, \varphi )_{L^2}
		= ( \Aperp \mathfrak{f}_{\bm c}^{\sharp}, \varphi )_{H^1_0}.
	\end{align*}
	Using the Cauchy--Schwarz inequality, the definition of ${\bm Y}$ in \eqref{eq:X}, and the definition of ${\bm D}_\bot$ in \eqref{eq:lowerdef} in this order, we obtain
	\begin{align*}
		( {\bm c}^{\rm T} {\bm Q}_\bot^{\sharp \rm T} {\bm d} )^2
		\le \| \Aperp \mathfrak{f}_{\bm c}^{\sharp} \|_{H^1_0}^2 \| \varphi \|_{H^1_0}^2
		= ( {\bm c}^{\rm T} {\bm Y} {\bm c} ) ( {\bm d}^{\rm T} {\bm D}_\bot {\bm d} ).
	\end{align*}
	Since the above inequality holds for any ${\bm d} \in {\mathbb R}^m$, we take, in particular, ${\bm d} = ( {\bm D}_\bot + \epsilon I_m )^{-1} {\bm Q}_\bot^{\sharp} {\bm c}$.
	Then, by the definition of $\underline{\bm Y}$, we have ${\bm c}^{\rm T} {\bm Q}_\bot^{\sharp \rm T} {\bm d} = {\bm c}^{\rm T} \underline{\bm Y} {\bm c}$.
	Moreover, from $\epsilon I_m \succeq {\bm 0}$, we have ${\bm d}^{\rm T} {\bm D}_\bot {\bm d} \le {\bm d}^{\rm T} ( {\bm D}_\bot + \epsilon I_m ) {\bm d} = {\bm c}^{\rm T} \underline{\bm Y} {\bm c}$.
	Using these in the above inequality, we have
	\begin{align*}
		( {\bm c}^{\rm T} \underline{\bm Y} {\bm c} )^2
		= ( {\bm c}^{\rm T} {\bm Q}_\bot^{\sharp \rm T} {\bm d} )^2
		\le ( {\bm c}^{\rm T} {\bm Y} {\bm c} ) ( {\bm d}^{\rm T} {\bm D}_\bot {\bm d} )
		\le ( {\bm c}^{\rm T} {\bm Y} {\bm c} ) ( {\bm c}^{\rm T} \underline{\bm Y} {\bm c} ).
	\end{align*}
	Since ${\bm D}_\bot + \epsilon I_m$ is positive definite, we have ${\bm c}^{\rm T} \underline{\bm Y} {\bm c} \ge 0$.
	If ${\bm c}^{\rm T} \underline{\bm Y} {\bm c} > 0$, it suffices to divide both sides by ${\bm c}^{\rm T} \underline{\bm Y} {\bm c}$, and if ${\bm c}^{\rm T} \underline{\bm Y} {\bm c} = 0$, we use ${\bm Y} \succeq {\bm 0}$; in either case, we obtain ${\bm c}^{\rm T} \underline{\bm Y} {\bm c} \le {\bm c}^{\rm T} {\bm Y} {\bm c}$.
	Since ${\bm c}$ is arbitrary, we obtain $\underline{\bm Y} \preceq {\bm Y}$.
	Similarly, $\underline{\bm X} \preceq {\bm X}$ holds by the above proof with $\mathfrak{f}_i^{\sharp}$, ${\bm Q}_\bot^{\sharp}$, ${\bm Y}$ replaced by $\mathfrak{f}_i$, ${\bm Q}_\bot$, ${\bm X}$, respectively.
	Finally, since ${\bm 0} \preceq \underline{\bm X} \preceq {\bm X}$, ${\bm 0} \preceq \underline{\bm Y} \preceq {\bm Y}$, using Lemma~\ref{lem:mono} and \eqref{eq:exact} in Theorem~\ref{thm:exact} in this order, we have
	\begin{align*}
		\bigl\| \underline{\bm X}^{\frac{1}{2}} {\bm G}^{-1} \underline{\bm Y}^{\frac{1}{2}} \bigr\|_2
		\le \bigl\| {\bm X}^{\frac{1}{2}} {\bm G}^{-1} {\bm Y}^{\frac{1}{2}} \bigr\|_2
		= \| \Theta \|_{\B(V_\bot)},
	\end{align*}
	and we obtain \eqref{eq:lowerbound}.
\end{Proof}

Next, for the numerical examples with the three discretizations considered in Section~\ref{subsec:square}, we present the results of the lower bound of the norm $\| \Theta \|_{\B(V_\bot)}$ of the second term obtained using Theorem~\ref{thm:lower}.
First, the results of the lower bound \eqref{eq:lowerbound} are shown in Table~\ref{tab:sharp}.
The lower bound was computed with $q := 2k$, with
$\varphi_s := (I - R_N) \theta_s$ taken as $\{ \varphi_s \}$ from the basis $\theta_s$ of $V_h^{q} \cap \Hz$, and with $\epsilon = 2.6 \times 10^{-6} \max_s ({\bm D}_\bot)_{ss}$.

\begin{table}[t]
	\centering
	\caption{Sharpness of the estimate of the second term $\| \Theta \|_{\B(V_\bot)}$. The lower bound is obtained by \eqref{eq:lowerbound}. The upper bound $\beta$ is the same as the value of the proposed method in Table~\ref{tab:theta}.}
	\label{tab:sharp}
	\begin{tabular}{ccccc}
		\toprule
		$k$ & $q$ & $h$ & Lower bound & Upper bound $\beta$ \\
		\midrule
		2 & 4 & $\sqrt{2}/4$ & 0.02815  & 0.02822 \\
		2 & 4 & $\sqrt{2}/8$ & 0.003113 & 0.003115 \\
		3 & 6 & $\sqrt{2}/4$ & 0.003696 & 0.003703 \\
		\bottomrule
	\end{tabular}
\end{table}

The relative difference from the lower bound \eqref{eq:lowerbound} is $0.23\%$ for $k = 2$, $h = \sqrt{2}/4$, $0.05\%$ for $k = 2$, $h = \sqrt{2}/8$, and $0.17\%$ for $k = 3$, $h = \sqrt{2}/4$, and
$\beta$ almost coincides with $\| \Theta \|_{\B(V_\bot)}$.

\section{Three-dimensional decagonal prism domain}
\label{app:decaprism}

In this appendix, we present the results of applying the method of this paper to a three-dimensional domain.
Let $\omega$ be the decagon with vertices $(1, 1/2)$, $(7/8, 13/16)$, $(5/8, 1)$, $(3/8, 1)$, $(1/8, 13/16)$, $(0, 1/2)$, $(1/8, 3/16)$, $(3/8, 0)$, $(5/8, 0)$, $(7/8, 3/16)$, and,
with the convection field $b(x,y,z) := \frac{27}{4} ( -y + 1/2, \, x - 1/2, \, 0 )^{\rm T}$, we consider the problem
\begin{align}
	\label{eq:decaprism}
	\left\{ \begin{array}{ll}
		-\Delta u = b \cdot \nabla u + 1 + u + u^2 - \frac{1}{1000} u^3 & \mbox{in} ~ \Omega := \omega \times (0,1), \\
		u = 0 & \mbox{on} ~ \partial \Omega
	\end{array} \right.
\end{align}
obtained by setting $c_0 = c_1 = c_2 = 1$, $c_3 = -1/1000$ in \eqref{eq:gpoly}. We have $\mathrm{div}\, b = 0$.
For this problem, we compare the performance of the proposed method with the criteria of Watanabe--Kinoshita--Nakao \cite{watanabe2020improvements}.

\begin{figure}[t]
	\centering
	\includegraphics[width=0.45\linewidth]{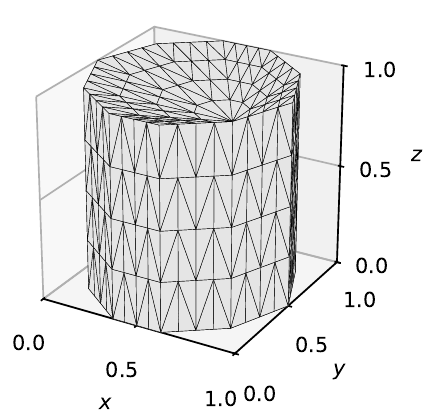}
	\hspace{0.02\linewidth}
	\includegraphics[width=0.50\linewidth]{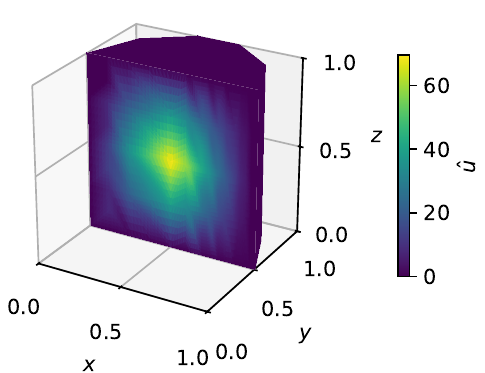}
	\caption{Boundary faces of the tetrahedral mesh of the decagonal prism domain (left) and $\hat{u}$ for $k = 2$ on the surface of the half cut by the plane $y = 1/2$ (right).}
	\label{fig:decaprism}
\end{figure}

As the tetrahedral mesh, we use the one with $h = 5\sqrt{5}/32$ and $1536$ elements.
The boundary faces of the tetrahedral mesh used are shown on the left of Fig.~\ref{fig:decaprism}.
The degree of the Lagrange finite elements is $k = 2$.
In this case, the dimension of $V_N$ is $N = 1519$.
Since $\mathfrak{f}_i$, $\mathfrak{f}_i^{\sharp}$, and $f(\hat{u})$ are polynomials of degree at most $3k$ on each element, we set $q := 3k$.
We take $V_N$ and $X_M$ as in Section~\ref{subsec:setting} and use $RT_q$ as $\Lambda$ in Section~\ref{subsec:upper-second}.
The approximate solution $\hat{u} \in V_N$ is obtained by solving the Galerkin equation by Newton's method from the initial guess in which all degrees of freedom are set to $30$.
The obtained approximate solution $\hat{u}$ is shown on the right of Fig.~\ref{fig:decaprism} by colors on the surface of the half of $\Omega$ cut by the plane $y = 1/2$.
The value of $\| \hat{u} \|_{L^\infty}$ is approximately $69.7$.
Note that, by interval arithmetic, $\langle F'[\hat{u}] \hat{u}, \hat{u} \rangle \le -9271 < 0$ holds, and hence $F'[\hat{u}]$ is not coercive.

The constants that are determined only by the domain $\Omega$ and the convection field $b$, independently of the discretization, are as follows.
We have $\| b \|_{L^\infty} = 27 \sqrt{17} / 32 \le 3.479$, and the upper bounds of the constants in \eqref{eq:embedconst} are $C_{s,2} \le 0.1827$, $C_{s,4} \le 0.3100$.

The upper bounds of the projection error constant $C_h$, $\overline{C}_2$ in \eqref{eq:C2}, $\gamma$ in \eqref{eq:gamma}, $C_h^2 \gamma$ in Theorem~\ref{thm:firstfield}, and the first term $C_h \overline{C}_2$ of the existing method \eqref{def:kappaLD}, which are used in the estimate of the first term $\Xi$, were
\begin{align*}
	C_h \le 0.07428, \quad
	\overline{C}_2 \le 12.83, \quad
	\gamma \le 125.8, \quad
	C_h^2 \gamma \le 0.6939, \enspace
	C_h \overline{C}_2 \le 0.9523.
\end{align*}
The upper bounds of $\beta$ in Theorem~\ref{thm:bound}, $\rho_L$, $\rho_D$, $\overline{C}_1^{\sharp}$ in \eqref{def:rhoLD}, and the second terms $C_h \overline{C}_2 \rho_L$, $C_h^2 \overline{C}_1^{\sharp} \rho_D$ of the existing method \eqref{def:kappaLD}, which are used in the estimate of the second term $\Theta$, were
\begin{align*}
	& \beta \le 0.1739, \quad
	\rho_L \le 4.359, \quad
	\rho_D \le 37.66, \quad
	\overline{C}_1^{\sharp} \le 26.46, \\
	& C_h \overline{C}_2 \rho_L \le 4.151, \quad
	C_h^2 \overline{C}_1^{\sharp} \rho_D \le 5.496.
\end{align*}
The upper bounds of the sums, $\kappa_{\rm LM}$ in \eqref{def:kappaLM} and $\kappa_L$, $\kappa_D$ in \eqref{def:kappaLD}, were
\begin{align*}
	\kappa_{\rm LM} \le 0.8678, \quad
	\kappa_L \le 5.103, \quad
	\kappa_D \le 6.449.
\end{align*}
As a result, for the proposed method, $\kappa_{\rm LM}$ was verified to be less than $1$, and the bijectivity of $S$ was proved by Theorem~\ref{lem:coercive}.
Moreover, the nonsingularity of ${\bm G}$ was also verified, and the bijectivity of $T$ was proved.
Therefore, the bijectivity of $F'[\hat{u}]$ was proved by Theorem~\ref{thm:gauss}.
On the other hand, for the two criteria of the existing method \eqref{def:kappaLD}, neither $\kappa_L$ nor $\kappa_D$ was less than $1$, and the bijectivity could not be proved.

As $K$ in Theorem~\ref{thm:newton}, we use \eqref{eq:Kpoly}, which is obtained from Lemma~\ref{lem:lip} in the case where $g$ is given by \eqref{eq:gpoly} with $c_3 \neq 0$.
As the results of the verification of the existence of a solution using Theorem~\ref{thm:newton}, the upper bounds of $\delta_\bot$, $\delta_T$, $\delta_{CT}$ in \eqref{eq:epsdef}, $1/(1 - \kappa_{\rm LM})$ in \eqref{eq:Sinv}, $\tau_T$, $\tau_{TB}$, $\tau_{CT}$ in \eqref{eq:taubeta}, $\ell$ in \eqref{eq:linv}, $\eta$ in \eqref{eq:etabound}, and $2K\eta$ were
\begin{align*}
	& \delta_\bot \le 10.31, \quad
	\delta_T \le 4.196 \times 10^{-10}, \quad
	\delta_{CT} \le 1.639 \times 10^{-11}, \\
	& \frac{1}{1 - \kappa_{\rm LM}} \le 7.562, \quad
	\tau_T \le 5.056, \quad
	\tau_{TB} \le 0.9272, \quad
	\tau_{CT} \le 0.9270, \\
	& \ell \le 16.85, \quad
	\eta \le 106.3, \quad
	2K\eta \le 163.3,
\end{align*}
and $2K\eta < 1$ did not hold, so the existence was not proved.

\section*{CRediT authorship contribution statement}
Kouta Sekine: Conceptualization, Methodology, Software, Validation, Formal analysis, Investigation, Visualization, Writing -- original draft, Writing -- review \& editing.

\section*{Declaration of competing interest}
Declarations of interest: none.

\section*{Funding}
This work was supported by JSPS KAKENHI Grant Number JP26K06930.

\section*{Data availability}
The programs used for the computations and the computed results are available at \url{https://github.com/koutasekine/schur-coercivity-hypercircle}.

\section*{Declaration of generative AI and AI-assisted technologies in the manuscript preparation process}
During the preparation of this work, the author used Claude (Anthropic) in order to check the consistency
of the manuscript, to suggest revisions of its wording and structure, to write the scripts that plot the
figures from the computed data, and to translate the manuscript from Japanese into English.
The author also used Claude Code (Anthropic) to implement the programs for the numerical experiments
according to the author's design.
After using these tools, the author reviewed and edited the content as needed and takes full
responsibility for the content of the published article.

\bibliographystyle{elsarticle-num-names-sorted}
\bibliography{paper_adv}



\end{document}